\documentclass[11pt,letterpaper]{article}
\usepackage[T1]{fontenc}
\usepackage[utf8]{inputenc}
\usepackage{lmodern}
\usepackage[margin=1in]{geometry}
\usepackage{amsmath,amssymb,amsthm,mathtools}
\usepackage{booktabs,array,microtype,xcolor}
\usepackage{xurl}
\usepackage[backref=section,colorlinks=true,linkcolor=blue!45!black,citecolor=blue!45!black,urlcolor=blue!45!black]{hyperref}
\makeatletter
\newcounter{citationsite}
\NewCommandCopy{\originalcite}{\cite}
\RenewDocumentCommand{\cite}{o m}{%
  \leavevmode
  \begingroup
    \stepcounter{citationsite}%
    \edef\@currentHref{citationsite.\arabic{citationsite}}%
    \let\@currentlabel\@currentHref
    \Hy@raisedlink{\hypertarget{\@currentHref}{}}%
    \IfNoValueTF{#1}{\originalcite{#2}}{\originalcite[#1]{#2}}%
  \endgroup
}
\makeatother
\renewcommand*{\backrefalt}[4]{\ifnum#1>0\relax#2\fi}

\usepackage{fancyhdr,needspace}
\allowdisplaybreaks[2]
\numberwithin{equation}{section}
\newtheorem{theorem}{Theorem}[section]
\newtheorem{proposition}[theorem]{Proposition}
\newtheorem{lemma}[theorem]{Lemma}
\newtheorem{corollary}[theorem]{Corollary}
\theoremstyle{definition}
\newcommand{\Q}{\mathbb Q}
\newcommand{\Z}{\mathbb Z}

\newcommand{\C}{\mathbb C}
\newcommand{\Fp}{\mathbb F_p}
\newcommand{\dd}{\,\mathrm d}
\newcommand{\J}{\mathcal J}
\newcommand{\Bfun}{\mathcal B}
\newcommand{\floor}[1]{\left\lfloor #1\right\rfloor}

\newcommand{\pos}[1]{\left(#1\right)_+}

\DeclareMathOperator{\arcosh}{arcosh}

\newcommand{\rowtitle}[1]{\smallskip\noindent\emph{#1.}\enspace}
\title{The irrationality of \texorpdfstring{$\zeta(5)$}{zeta(5)}\\ and finite windows of odd zeta values}
\author{Morley Davidson}
\date{3 December 2026}
\hypersetup{pdfauthor={Morley Davidson},pdftitle={The irrationality of zeta(5) and finite windows of odd zeta values}}
\begin{document}
\maketitle

\begin{abstract}
We give a new proof of the irrationality of \(\zeta(5)\) using positive
Gram determinants of factorially normalized polynomials. A local
restriction argument bounds the factor needed to make the determinant a
primitive integer polynomial, and an explicit logarithmic potential
gives a decay estimate at \(\zeta(5)\). Lean verifies the proof and its
finite inequalities. In companion papers, related determinant
constructions give substantially sharper upper bounds for the
irrationality measures of \(\zeta(2)\), \(\zeta(3)\), and \(\zeta(5)\).

For finite windows, we use a Pearson relation to select nonzero minors
of Hankel matrices formed from derivatives of rational functions, then
combine uniform estimates for these minors with finite arithmetic and
contour certificates. In each of the windows \(\{5,7\}\),
\(\{7,9,11,13\}\), \(\{9,11,\ldots,21\}\), and \(\{15,17,\ldots,41\}\),
at least one of the corresponding zeta values is irrational. The
disjoint windows beginning at \(7\) and \(15\) together give at least
two irrational values among \(\zeta(7),\zeta(9),\ldots,\zeta(41)\).
\end{abstract}

\begingroup
\setcounter{tocdepth}{2}
\small
\tableofcontents
\endgroup

\section{Introduction}\label{sec:intro}

The Riemann zeta function is given for real \(s>1\) by the familiar
series of reciprocal powers
\[
 \zeta(s)=\sum_{j=1}^{\infty}\frac{1}{j^s}.
\]
We give a new proof of the irrationality of \(\zeta(5)\), independent
of the proof set out in Fauzan's September 2026 preprint \cite{fauzan}.
Within days, Firsching \cite{firsching} and Romik \cite{romik} posted
Lean formalizations of the argument. Lai \cite{lai} gives an expanded
account of that earlier argument, with a few minor corrections.
Ap\'ery proved that \(\zeta(3)\)
is irrational \cite{apery}, and Ball and Rivoal proved that infinitely
many odd zeta values are irrational \cite{ball-rivoal}. Zudilin proved
that at least one of \(\zeta(5),\zeta(7),\zeta(9),\zeta(11)\) is
irrational \cite{zudilin01,zudilin04}.

We derive a positive measure from the Binet integral
for the digamma function. Its polynomial moments are rational, and
its Stieltjes values for simple poles at negative integer squares are
affine in \(\zeta(5)\). This gives a Gram determinant \(F_N(X)\in\Q[X]\) that
is positive at \(X=\zeta(5)\). Our chosen factorial window leaves a
common set of roots in every basis polynomial. The arithmetic proof
uses these roots to save prime powers and uses the rank of a finite
restriction map to bound the cost of clearing denominators. A
logarithmic potential gives the decay of the determinant at
\(\zeta(5)\). The arithmetic cost and analytic saving both have
scale \(N^2\), whereas a putative rational denominator contributes
only \(O(N)\) to the logarithm.

We use a different family of determinants to establish lower bounds
for the number of irrational values in several finite windows of odd
arguments. A partial-fraction expansion of a differentiated rational function
produces exactly the odd zeta values in the prescribed window. A
Pearson relation, here a polynomial identity induced by shifting
the summation variable by one, forces the associated Hankel matrix
to have rank close to its order. The rank bound is uniform under
complex substitution for the selected zeta values. Under simultaneous
rationality it therefore supplies a nonzero rational minor. Contour
estimates bound that minor from above, while its prime valuations
give an incompatible lower bound. Both estimates are uniform over
the possible row and column sets.

For odd \(a\le b\), denote the index set \(\{a,a+2,\ldots,b\}\)
by \([a,b]_{\mathrm{odd}}\). The following table records the
irrationality assertions proved below. Distinct indices correspond
to distinct values because \(\zeta(s)\) is strictly decreasing for
\(s>1\).

\begin{center}
\begin{tabular}{@{}lcl@{}}
\toprule
Odd arguments & At least this many irrational values & Proof\\
\midrule
\(5\)                            & \(1\) & Section~\ref{sec:singleton}\\
\(5,7\)                          & \(1\) & Section~\ref{sec:pair}\\
\(7,9,11,13\)                    & \(1\) & Section~\ref{sec:four}\\
\([9,21]_{\mathrm{odd}}\)         & \(1\) & Section~\ref{sec:seven}\\
\([15,41]_{\mathrm{odd}}\)        & \(1\) & Proposition~\ref{prop:block15}\\
\([5,21]_{\mathrm{odd}}\)         & \(2\) & Corollary~\ref{cor:two21}\\
\([7,41]_{\mathrm{odd}}\)         & \(2\) & Section~\ref{sec:fortyone}\\
\bottomrule
\end{tabular}
\end{center}

The four- and seven-value windows overlap at \(9,11,13\), so a single
irrational value could account for both rows. To obtain two distinct
irrational values, we use disjoint windows. The row ending at \(41\),
for example, combines \(\{7,9,11,13\}\) and \([15,41]_{\mathrm{odd}}\).

The finite-window assertions appeared in the companion reports
\cite{four-note,extensions-note,fortyone-note}.
Section~\ref{sec:foundations} collects the determinant estimates.
Section~\ref{sec:singleton} presents the new proof for \(\zeta(5)\),
compares the two determinant arguments, and gives the independent
Pearson proof for \(\{5,7\}\).

For an irrational real number \(\xi\), its irrationality measure
\(\mu(\xi)\) is the supremum of the real numbers \(u\) for which
\(\lvert \xi-p/q\rvert<q^{-u}\) holds for infinitely many reduced
fractions \(p/q\) with \(q>0\). In companion papers
\cite{zeta2-measure,cubic-measure,quintic-measure}, we develop related
determinant constructions that give the improved upper bounds
\[
 \mu(\zeta(2))<4.533,\qquad
 \mu(\zeta(3))<4.613,\qquad
 \mu(\zeta(5))<43.535.
\]
The bound for \(\zeta(5)\) is about half of Litsey's bound of \(86.52\)
\cite[Remark~7.4]{litsey}.

\section*{Acknowledgements}
I am grateful to Hugh Montgomery, whose course in transcendence theory
at Michigan sparked my lasting interest in the arithmetic of zeta
values. I used OpenAI's ChatGPT and Codex to explore determinant
families, develop arguments, write and check computational certificates,
and assist in preparing the manuscript. I take responsibility
for the proof, the references, and the final text.

\section{Determinant estimates}\label{sec:foundations}

For the \(\zeta(5)\) proof, we construct a positive Gram
determinant and bound both its primitive normalization factor
and its value at \(\zeta(5)\). The unshifted case at \(\zeta(3)\)
gives a worked example with closed-form constants. The finite-window
proofs use the rank of a Hankel matrix to select a nonzero minor.
Contour estimates and prime valuations then give upper and lower
bounds for that minor.

\subsection{The positive functional and the factorial window}\label{sec:positive}

Put \(\xi=\zeta(5)\) and \(f(x)=(e^{2\pi x}-1)^{-1}\) for \(x>0\).
Define a measure \(\mu\) by
\[
 \int g(t)\,\dd\mu(t)=\int_0^\infty g(x^2)w(x)\,\dd x,
 \qquad w(x)=\frac{x^5}{12}f^{(4)}(x).
\]
Use the convention \(z/(e^z-1)=\sum_{n\ge0}\mathrm B_nz^n/n!\) for the
Bernoulli numbers, and put \(H_a^{(s)}=\sum_{j=1}^a j^{-s}\), with
\(H_0^{(s)}=0\).

\begin{lemma}\label{lem:moments}
The measure has positive density on \(t>0\) and all its moments are
finite. For every \(e\ge0\) and \(y>0\),
\begin{align}
 \mu_e:=\int t^e\,\dd\mu(t)
   &=\frac{(-1)^e(2e+3)(2e+4)(2e+5)}{24}\mathrm B_{2e+2},
   \label{eq:moments}\\
 \int\frac{\dd\mu(t)}{t+y^2}
   &=y^4\zeta(5,y)-\frac1{2y}-\frac14 ,
   \qquad \zeta(5,y)=\sum_{j\ge0}(j+y)^{-5}.
   \label{eq:stieltjes}
\end{align}
\end{lemma}
\begin{proof}
The exponential series gives
\(f^{(4)}(x)=(2\pi)^4\sum_{j\ge1}j^4e^{-2\pi jx}\).
The Laurent series at \(0\) gives \(w(0)=1/\pi\) by continuity.
Together these give \(0<w(x)\ll(1+x^5)e^{-2\pi x}\). Integrating
the positive series term by term gives
\((2e+5)!\zeta(2e+2)/(12(2\pi)^{2e+2})\), which is
\eqref{eq:moments} by Euler's even-zeta formula \cite[\S25.6]{dlmf}.

For the transform, put \(K(y)=\int_0^\infty xf(x)/(x^2+y^2)\,\dd x\).
Binet's identity gives \(2K(y)=\log y-1/(2y)-\psi(y)\), where
\(\psi\) is the digamma function \cite[\S5.9.15]{dlmf}.
Integrate by parts four times in the transform. Each boundary
product at zero is \(O(x)\), and the products at infinity decay
exponentially. In
\[
 \frac{x^5}{x^2+y^2}=x^3-y^2x+\frac{y^4x}{x^2+y^2},
\]
the first two terms have zero fourth \(x\)-derivative. The last term
can be differentiated four times in \(y\) after taking out \(y^4\),
because \(x/(x^2+y^2)\) is harmonic. Derivatives can pass through
the integral locally uniformly for \(y>0\). The result is
\(y^4K^{(4)}(y)/12\), and the series for \(\psi\) gives
\(K^{(4)}(y)=12\zeta(5,y)-3/y^4-6/y^5\).
\end{proof}

On rational functions with only simple poles among the \(-i^2\),
\(i\in\Z_{>0}\), polynomial division and partial fractions define
a \(\Q\)-linear map \(\J_X\) by
\begin{equation}\label{eq:J}
 \J_X(t^e)=\mu_e,\qquad
 \J_X((t+i^2)^{-1})=k_i(X)
   :=i^4(X-H_{i-1}^{(5)})-\frac{1}{2i}-\frac14.
\end{equation}
Its values lie in \(\Q[X]\) and have degree at most one.
By Lemma~\ref{lem:moments}, \(\J_\xi\) is integration against \(\mu\).

Let \(N\) tend to infinity through positive multiples of \(20\).
Throughout the singleton argument use
\begin{equation}\label{eq:single-params}
 s=\frac1{20},\qquad \rho=\frac54,\qquad \delta=\rho-s=\frac65,
 \qquad m=sN,\quad R=\rho N,\quad r=R-m .
\end{equation}
Put
\[
 P_j(z)=\frac{\prod_{a=0}^{j-1}(z-a^2)}{(2j)!},\quad
 B_j(t)=P_j(-t),\quad D_N(t)=\prod_{i=1}^N(t+i^2)
\]
and define the matrix on \(0\le j,k<R\) and its principal determinant by
\begin{equation}\label{eq:single-matrix}
 A_{N,R}(X)_{jk}=(N!)^2\J_X\!\left(\frac{B_jB_k}{D_N}\right),\qquad
 F_N(X)=\det\bigl(A_{N,R}(X)_{jk}\bigr)_{m\le j,k<R}.
\end{equation}
At \(X=\xi\), the matrix on the window is positive definite, since
the \(B_j\) have distinct degrees and \(\dd\mu/D_N\) has positive
density. In particular, \(F_N(\xi)>0\). The entries are affine in \(X\),
so \(\deg F_N\le r\). In fact, the coefficient of \(X\) in the matrix
is a sum of rank-one matrices at \(t=-i^2\) with \(i\ge m\).
The terms with \(i<m\) vanish on the window, giving
\(\deg F_N\le N-m+1\).

For a rational polynomial \(G\ne0\), write \(v_p(G)\) for the minimum
of its nonzero coefficient valuations. Define
\begin{equation}\label{eq:primitive}
 Q_N=\prod_p p^{-v_p(F_N)}.
\end{equation}
This positive rational makes \(Q_NF_N\) a primitive integer
polynomial. Negative prime exponents in \(Q_N\) encode common
divisibility of the coefficients. The valuation on polynomials is
additive under products: after dividing by the respective powers
of \(p\), the two reductions have nonzero product in \(\Fp[X]\).

\subsection{Coefficient valuations in the factorial window}\label{sec:single-arith}

The arithmetic estimates will be applied to \(\Q[X]\) before any
specialization of \(X\). Write \(\mathcal O_p=\Z_{(p)}\).
An \(\mathcal O_p\)-valued polynomial on the integers has an
\(\mathcal O_p\)-linear expansion in \(\binom{x}{a}\): the coefficients
are its forward differences at \(0\). For even polynomials one may
instead use \(1,2P_1(x^2),2P_2(x^2),\ldots\), since
\begin{equation}\label{eq:central}
 2P_j(x^2)=\binom{x+j}{2j}+\binom{x+j-1}{2j}\qquad(j\ge1).
\end{equation}
The \(j\)th polynomial takes the value \(1\) at \(x=j\) and vanishes
at the earlier nodes. These facts also show that products in the
\(P_j(x^2)\) basis lose at most two powers of \(2\), and no odd-prime
factor.

Let \(\Bfun(x^a)=\mathrm B_a\), extended linearly. The binomial
generating function gives
\[
 \Bfun\binom{x}{a}=\frac{(-1)^a}{a+1},\qquad
 \frac{\dd}{\dd x}\binom{x}{a}
   =\sum_{b=1}^{a}\frac{(-1)^{b-1}}b\binom{x}{a-b}.
\]
In particular, one derivative or one Bernoulli evaluation on
integer-valued polynomials of degree \(L\) loses at most
\(\floor{\log_p(L+1)}\) powers of \(p\). Two more identities,
verified on monomials or by the Bernoulli generating series, are
\begin{equation}\label{eq:Bernoulli-tools}
 \J_X(q(t))=\frac1{24}\Bfun_x\!\left[\frac{\dd^3}{\dd x^3}
                      \{x^5q(-x^2)\}\right],
 \qquad
 \Bfun_x(U(x))=\frac1p\sum_{c=0}^{p-1}\Bfun_Y(U(c+pY)).
\end{equation}
If \(a<p^2\), the denominator of \(\binom{c+pY}{a}\) has valuation
\(\floor{a/p}\). At least this many linear factors in the numerator
have a factor \(p\). After division the polynomial is integral at
\(p\), and at most \(\floor{a/p}\) factors contribute \(Y\) to its
reduction. Thus for an integer-valued polynomial \(g\) of degree
\(L<p^2\), \(g(c+pY)\in\mathcal O_p[Y]\) and its reduction has
degree at most \(\floor{L/p}\).

\begin{lemma}\label{lem:crude}
With \(L_p=\floor{\log_p(4R+4)}\), every entry of \(A_{N,R}(X)\)
has valuation at least \(-9L_p-v_p(96)\).
In particular, the contribution to \(\log Q_N\) from primes
\(p\le N^{9/10}\) is bounded above by \(o(N^2)\).
\end{lemma}
\begin{proof}
By \eqref{eq:central}, it suffices to study
\((N!)^2\J_X(P_j(-t)/D_N(t))\) for \(j\le2R-2\), allowing two
powers of \(2\) in the basis expansion. For \(j\le N\) the simple
residue at \(-i^2\) uses
\[
 D_N'(-i^2)=\frac{(-1)^{i-1}(N-i)!(N+i)!}{2i^2},
 \qquad
 \frac{(N!)^2}{(N-i)!(N+i)!}
     =\frac{\binom{2N}{N-i}}{\binom{2N}{N}} .
\]
Legendre's formula bounds the loss in this ratio by \(L_p\).
Equation \eqref{eq:central} bounds \(P_j(i^2)\), while
\eqref{eq:J} bounds the loss in \(k_i\) by \(5L_p+2v_p(2)\).
At \(j=N\) the polynomial quotient contributes only
\((-1)^N\mu_0/\binom{2N}{N}\), with \(\mu_0=5/12\).

For \(j>N\), write \(a=j-N-1\). After exact cancellation by \(D_N\),
the polynomial inside the third derivative in
\eqref{eq:Bernoulli-tools} is, up to sign,
\[
 \frac{(N!)^2}{(2j)!}x^7
             \prod_{\ell=N+1}^{j-1}(x-\ell)(x+\ell).
\]
Both strings of consecutive factors are divisible by \(a!\) at
every integer \(x\). The remaining scalar equals
\(\{j^2\binom{2j}{j}\binom{j-1}{N}^2\}^{-1}\), which loses at
most \(5L_p\). Three derivatives and Bernoulli evaluation lose at
most \(4L_p\), and the factor \(24\) together with the basis loss
accounts for \(96\). The determinant bound multiplies the entry
valuation loss by \(r\), and \(\sum_{p\le N^{9/10}}L_p\log p
\ll N^{9/10}\log N\) gives the claimed negligible contribution.
\end{proof}

\begin{lemma}[Restriction at a prime]\label{lem:restriction}
Suppose \(p>5\) and \(p^2>4R+20\). Write \(N=qp+\sigma\),
\(0\le\sigma<p\), and put
\[
 \epsilon=\floor{2\sigma/p},\qquad H=2q+1+\epsilon,\qquad
 D=\floor{(2R-2)/p},\qquad
 w_p=\begin{cases}\sigma,&\epsilon=0,\\
                  \sigma-(p-1)/2,&\epsilon=1.
       \end{cases}
\]
Then
\begin{equation}\label{eq:rank-valuation}
 v_p(F_N)\ge -(4+\epsilon)r-\min\{r,(D+1)w_p\}.
\end{equation}
\end{lemma}
\begin{proof}
Let \(V\) be the \(\mathcal O_p\)-span of the \(P_j(x^2)\) for \(j<R\).
For \(1\le c\le(p-1)/2\), put
\(T_c=\{a\in\Z:1\le |c+pa|\le N\}\). Its cardinality is
\(H_c=2q+\mathbf 1_{c\le\sigma}+\mathbf 1_{p-c\le\sigma}\).
There are \(w_p\) classes with \(H_c=H\). Reduction of
\(g(c+pY)\) in these classes defines a map
\(V/pV\longrightarrow\bigoplus_{H_c=H}\Fp[Y]_{\le D}\).
We show that its kernel lies in the radical of the scaled form
\(p^{5+\epsilon}A_{N,R}\) modulo \(p\).

For \(f,g\in V\), let \(I\) be the truncation of \(fg\) through
\(P_N(x^2)\) in the even Newton basis. It agrees with \(fg\) at
\(0,\pm1,\ldots,\pm N\). The even polynomial quotient
\[
 Q_{f,g}=(N!)^2(fg-I)/D_N(-x^2)
\]
therefore exists. On a nonzero class,
\[
 D_N(-(c+pY)^2)=p^{H_c}
      \prod_{a\in T_c}(Y-a)\,U_c(Y),
\]
where \(U_c\) has nonzero constant reduction. Monic division by
the product preserves integrality of the numerator after
substitution, and division by \(U_c\) preserves its Gauss
valuation. Since \(v_p((N!)^2)=2q\), the substituted quotient has
valuation at least \(2q-H_c\). On the zero class the denominator
has instead the factor \(p^{2q}\prod_{a=1}^q(Y^2-a^2)\) times a
unit in Gauss valuation, so the same argument gives valuation
at least zero. If \(f\) is in the restriction kernel, then on
each maximal class \(I(c+pY)\) vanishes modulo \(p\) on the
\(H\) distinct levels of \(T_c\). Its reduction has degree at
most \(\floor{2N/p}=H-1\), so the numerator gains another
factor of \(p\). In general \(p^{1+\epsilon}Q_{f,g}\) is
integer-valued at \(p\), and on the kernel \(p^\epsilon Q_{f,g}\)
is integer-valued. By \eqref{eq:Bernoulli-tools}, the valuation
can decrease by at most four more, since \(4R+20<p^2\).
The constant polynomial part of \((N!)^2I/D_N\) comes from its
\(P_N\) term and has valuation at least \(-\epsilon\).

For the proper fractions at a nonzero node \(i\) in class \(c\),
the normalized residue scalar \((N!)^2/D_N'(-i^2)\) has valuation
\(2q-H_c+1\), and \(v_p(k_i)\ge-5\).
Only the maximal classes can reach valuation \(-(5+\epsilon)\),
and the factor \(f(i)\) gains a power on the kernel. At \(i\equiv0\)
the scalar has valuation \(2\) and \(v_p(k_i)\ge-1\).
The valuation of the \(X\)-coefficient of the whole form is at
least \(-\epsilon\), since the \(X\)-coefficient of \(k_i\) is
\(i^4\). Thus the reduction of the scaled form is constant in
\(X\) and has rank at most \((D+1)w_p\). Row operations over
\(\mathcal O_p\) on the window make at least
\(r-\min\{r,(D+1)w_p\}\) rows zero modulo \(p\).
Removing the scale from all rows proves \eqref{eq:rank-valuation}.
\end{proof}

For the upper prime ranges it is useful to change basis. Put
\(C_m(t)=\prod_{a=0}^{m-1}(-t-a^2)\) and
\(H_{kl}=\J_X(C_m(t)^2t^{k+l}/D_N(t))\) for \(0\le k,l<r\).
Triangularity gives the exact identity
\begin{equation}\label{eq:basis-monomial}
 F_N=\frac{(N!)^{2r}}{\prod_{j=m}^{R-1}((2j)!)^2}\det H .
\end{equation}

\begin{lemma}[The common roots]\label{lem:common-roots}
Let \(N/3<p\le N,\ p>2m,\ p>5,\ p^2>4R+20\). Put
\(q=\floor{N/p}\), \(\sigma=N-qp\), and
\[
 \begin{aligned}
 H_p&=N-p-(q-1), \qquad t_p=\min\{r,\pos{2R-N-2p+2}\},\\
 A_m(p)&=2(q-1)(m-1)+\min(m-1,\sigma)+\pos{m-p+\sigma}.
 \end{aligned}
\]
Then
\begin{equation}\label{eq:root-bound}
 v_p(\det H)\ge -7H_p+2A_m(p)-\min(t_p,r-H_p).
\end{equation}
For \(p>N\), \(H\) is integral coefficientwise.
\end{lemma}
\begin{proof}
Put \(t_i=-i^2\) and \(v_i=(t_i^k)_{0\le k<r}\).
Partial fractions express \(H\) as a polynomial-quotient matrix
plus the sum of the rank-one terms
\(C_m(t_i)^2k_i(X)v_iv_i^{\mathsf T}/D_N'(t_i)\).
The quotient moments have valuation at least \(-1\), and are
integral through index \(2p-4\). Indeed, when \(a+1<p^2\),
\eqref{eq:Bernoulli-tools} gives \(v_p(\mathrm B_a)\ge-1\) and
\(p\mathrm B_a\equiv\sum_{c=0}^{p-1}c^a\pmod p\) for \(a>0\).
Thus divisibility of \(a\) by \(p-1\) is necessary for a loss.
For \(a=2e+2\), the first three possible losses are canceled
by \((2e+3)(2e+4)(2e+5)\) in \eqref{eq:moments}.
The quotient in entry \(k,l\) has integral coefficients and
degree at most \(2m+k+l-N\). It follows that the fractional
part of the quotient matrix is supported in its last \(t_p\)
rows and columns. For a complementary minor of order \(a\), the
valuation loss is at most \(\min(a,t_p)\).

A nonzero class consisting only of the low pair \(i,p-i\)
gives an integral matrix. In fact
\(k_{p-i}(X)\equiv k_i(X)\pmod p\), by reflection in the harmonic
sum and \(\sum_{a=1}^{p-1}a^{-5}\equiv0\pmod p\).
The sum of the two divided differences has numerator zero
modulo \(p\) and denominator of valuation one. For \(p>N\)
every class is either a singleton with unit derivative denominator
or such a pair, and the quotient degree is below \(2p-3\).
This gives the last assertion.

For \(p\le N\), a nonzero reflected class with \(h\) nodes above
\(p\) has two low nodes and \(0\le h\le4\). In a determinant
term using \(\ell\) distinct nodes from this class, the two
evaluation minors are divisible by their Vandermonde products.
The derivative denominators lower the valuation by \(\ell(h+1)\),
and the \(k_i\) at high nodes lower it by at most \(5\min(\ell,h)\).
The two Vandermonde factors contribute at least \(\ell(\ell-1)\)
to the valuation. The total valuation loss is at most
\(5\min(\ell,h)+\ell(h+2-\ell)\). If the representative is
\(c<m\), the low node \(c\) vanishes, and \(C_m(t_i)^2\)
contributes another two powers of \(p\) at each remaining node.
The bound then has \(\ell(h-\ell)\) in place of \(\ell(h+2-\ell)\).
The respective maxima are \(7h\) and \(5h\) for \(h\ge1\).
When \(\ell<h\), each bound is at least \(h-\ell\) below its maximum.
All-low classes are integral by the reflection argument or
the common roots. The zero-class terms are integral because
the zero root of \(C_m\) contributes four powers of \(p\),
the derivative denominator lowers the valuation by \(2(q-1)\),
and \(k_i\) lowers it by at most one.

The total number of high nodes in nonzero classes is \(H_p\).
In a class \(c\) their number is
\(2(q-1)+\mathbf1_{c\le\sigma}+\mathbf1_{c\ge p-\sigma}\).
Summing for \(1\le c<m\) gives \(A_m(p)\). If \(\ell\) nodes
are used in total, the valuation loss from their terms is at most
\(7H_p-2A_m(p)-\pos{H_p-\ell}\). The loss from the remaining
quotient is at most \(\min(t_p,r-\ell)\). As \(r\ge H_p\),
\(\min(t_p,r-\ell)-\pos{H_p-\ell}\le\min(t_p,r-H_p)\).
The coefficientwise nonarchimedean inequality gives
\eqref{eq:root-bound}.
\end{proof}

\subsection{Decay of the positive Gram determinant}\label{sec:single-analytic}

Let \(h_{k,N,m}\) be the least squared norm of a real monic
polynomial of degree \(k\) for \(B_m(t)^2\,\dd\mu(t)/D_N(t)\).
Subtracting orthogonal projections attains this minimum. The
leading coefficient of \(B_{m+k}/B_m\) is
\((-1)^k(2m)!/(2m+2k)!\). Gram factorization gives
\begin{equation}\label{eq:gram-product}
 F_N(\xi)=\prod_{k=0}^{r-1}
          \frac{(N!)^2((2m)!)^2}{((2m+2k)!)^2}\,h_{k,N,m}.
\end{equation}
Define \(I_a(y)=\int_0^a\log(y^2+t^2)\,\dd t\) and
\(V_s(y)=2\pi y+I_1(y)-2I_s(y)\). Monotone Riemann sums give
\[
 D_N(N^2y^2)\ge N^{2N}e^{NI_1(y)},\qquad
 |B_m(N^2y^2)|^2\le
     \frac{N^{4m}}{((2m)!)^2}e^{2NI_s(y)}.
\]
These bounds extend to \(y=0\), where the second is immediate.

For \(b,t>0\), let \(\nu_{b,t}\) be the positive measure on \((-b,b)\)
with density
\[
 \frac{t\sqrt{b^2-x^2}}
      {2\pi\sqrt{t^2+b^2}(x^2+t^2)}.
\]
The logarithmic potential of \(\eta_{b,s}\) controls the norms of
the monic trial polynomials. For a polynomial of degree \(k\), we
choose \(b\) so that the mass \(u_s(b)\) is \(k/N\). The measure
and its mass are
\begin{align}
 \eta_{b,s}&=2\int_s^\infty \nu_{b,t}\,\dd t+\int_0^1\nu_{b,t}\,\dd t,
       \label{eq:eta-def}\\
 u_s(b)&=\frac{b+1-2s-\sqrt{1+b^2}+2\sqrt{s^2+b^2}}2 .
       \label{eq:mass}
\end{align}
In fact, the mass of \(\nu_{b,t}\) is
\((1-t/\sqrt{t^2+b^2})/2\). Integration in \(t\) gives
\eqref{eq:mass}, and \(u_s'(b)>0\) with \(u_s(0)=0\) and
\(u_s(b)\to\infty\). Denote its inverse by \(b_s(u)\).
The identity \(2\int_0^\infty\nu_{b,t}\,\dd t=\lambda_b\), where
\(\lambda_b\) has density \(\pi^{-1}\arcosh(b/|x|)\), follows by
substitution \(\sqrt{t^2+b^2}\) in the density integral. In
particular, \(\eta_{b,s}\le(3/2)\lambda_b\).

\begin{lemma}\label{lem:potential}
Let \(U_{b,s}(y)=\int\log|y-x|\,\dd\eta_{b,s}(x)\). With
\(u=u_s(b)\) one has \(4U_{b,s}(y)-V_s(y)\le\ell_s(u)\)
for all \(y\ge0\), with equality on \(0\le y\le b\), where
\begin{align}
 \ell_s(u)={}&2+4s\log s-4s+4u(\log(b/2)-1) \notag\\
   &-2\log\frac{1+\sqrt{1+b^2}}2
          +4s\log\frac{s+\sqrt{s^2+b^2}}{2s}.
 \label{eq:ell}
\end{align}
For \(u\) in a compact subinterval of \((0,\infty)\), the left
side decreases at a uniform linear rate for all sufficiently
large \(y\).
\end{lemma}
\begin{proof}
The Cauchy transform of \(\nu_{b,t}\) is
\[
 \int\frac{\dd\nu_{b,t}(x)}{z-x}
 =\frac{z-t\sqrt{z^2-b^2}/\sqrt{t^2+b^2}}{2(z^2+t^2)},
 \qquad z\notin[-b,b],
\]
where the square root is asymptotic to \(z\). Its jump gives the
stated density, the poles at \(\pm it\) cancel, and its expansion
at infinity gives the mass used above. Inside \((0,b)\) the real
part is \(y/(2(y^2+t^2))\). Substituting it in \eqref{eq:eta-def}
gives \(4U_{b,s}'=V_s'\). Outside \([0,b]\), the square-root
terms subtract strictly positive integrals, so \(4U_{b,s}'<V_s'\).
Continuity at \(0\) and \(b\) follows from the density bound by
\(\lambda_b\), for which the logarithmic singularity is uniformly
integrable in the location of the pole. For large \(y\),
\(U_{b,s}'(y)\le u/(y-b)\) and \(V_s'(y)\ge2\pi-4s/y\),
giving the uniform tail assertion.

Differentiating the density in \(b\) gives
\(\partial_b\eta_{b,s}=u_s'(b)\omega_b\), where \(\omega_b\) is the
unit arcsine measure on \([-b,b]\). The derivative has no endpoint
atoms, and its logarithmic moment at zero is \(\log(b/2)\).
It follows by evaluating at \(y=0\) that
\(\ell_s'(u)=4\log(b_s(u)/2)\).
The domination by \(\lambda_b\) gives
\(U_{b,s}(0)=O(b(1+|\log b|))\) as \(b\downarrow0\), so
\(\ell_s(0)=-V_s(0)=2+4s\log s-4s\). Integrating the derivative
by parts uses
\[
 \int_0^b\frac{u_s(v)}v\,\dd v =
 u_s(b)+\frac12\log\frac{1+\sqrt{1+b^2}}2
   -s\log\frac{s+\sqrt{s^2+b^2}}{2s},
\]
which is verified by differentiation and the value at \(b=0\).
This proves \eqref{eq:ell}.
\end{proof}

\begin{proposition}\label{prop:single-decay}
For \(u>0\), put \(b=b_s(u)\) and set
\begin{align}
 f_s(u)={}&4u\log\frac{b}{4(s+u)}
       +4s\log\frac{s+\sqrt{s^2+b^2}}{4(s+u)}
       -2\log\frac{1+\sqrt{1+b^2}}2, \qquad
 f_s(0)=-4s\log2 .\label{eq:single-profile}
\end{align}
Then
\begin{equation}\label{eq:decay-limit}
 \limsup_{N\to\infty}N^{-2}\log F_N(\xi)
     \le\int_0^\delta f_s(u)\,\dd u .
\end{equation}
\end{proposition}
\begin{proof}
Fix \(0<\varepsilon<\delta\) and \(\varepsilon N\le k\le\delta N\).
Choose \(b=b_s(k/N)\), and let \(\sigma\) be the image of
\(\eta_{b,s}\) under \(x\mapsto x^2\). Its density is bounded by
\(Cv^{-1/2}(1+|\log v|)\) on \((0,b^2)\) uniformly in this range.
Divide the support into \(k\) consecutive intervals of mass
\(1/N\), and take their coordinate midpoints \(v_j\). A subinterval
of length \(a\le1\) has mass \(O(\sqrt a(1+|\log a|))\).
Consequently, the quantile intervals have length at least \(N^{-3}\)
for all large \(N\), uniformly in \(k\).

The midpoint sum of \(\log|v-v_j|\) is at most its \(N\)-weighted
integral against \(\sigma\) plus \(O_\varepsilon(\log N)\),
uniformly in \(v\ge0\). On bounded \(v\)-intervals this follows
by removing the nearest cells and summing oscillations on the
two monotone portions. The distance to the remaining cells is
at least \(N^{-3}\). For the at most five removed cells the
negative part of their integral is bounded by
\[
 \int_0^\infty\min\{5/N,C(1+t)e^{-t/2}\}\,\dd t
 =O_\varepsilon(\log N/N).
\]
For \(v\) large relative to the support, the total oscillation
is bounded without deletions. By symmetry the integral at
\(v=y^2\) is \(2U_{b,s}(y)\). Thus the monic polynomial
\(\prod_j(t-N^2v_j)\) supplies
\[
 |p_{k,N}(N^2y^2)|^2\le
      N^{4k+O_\varepsilon(1)}e^{4NU_{b,s}(y)}.
\]

In the integral for its squared norm use \(x=Ny\), the Riemann
bounds for \(B_m,D_N\), and the density estimate of
Lemma~\ref{lem:moments}. Lemma~\ref{lem:potential} bounds the
exponent and controls the tail. This gives
\[
 \log h_{k,N,m}\le (4k+4m-2N)\log N-2\log((2m)!)
             +N\ell_s(k/N)+O_\varepsilon(\log N).
\]
After inserting this bound in \eqref{eq:gram-product},
the terms involving \((2m)!\) cancel exactly. For
\(u=k/N\), Stirling's formula makes the \(k\)th log
factor at most \(O_\varepsilon(\log N)\) plus
\[
 N\bigl(\ell_s(u)-2+4(s+u)-4(s+u)\log(2(s+u))\bigr).
\]
Here the \(2N\log N\) from \((N!)^2\) and the term
\(4(m+k)\log N\) from the scaled monic polynomial cancel
against the remaining factorial and root-product scalings.
Inserting \eqref{eq:ell} gives exactly \(N f_s(u)\).
For \(k<\varepsilon N\), use \(B_{m+k}/B_m\) divided by its
leading coefficient as the trial polynomial. The factor in
\eqref{eq:gram-product} is then bounded by
\(\int |B_{m+k}|^2\,\dd\mu\), since \(D_N(x^2)\ge (N!)^2\).
The inequality \(|B_j(x^2)|\le(x+j)^{2j}/(2j)!\) and the
exponential density show that the last integral is at most
\(e^{O(N)}N^{O(1)}\) for \(j\le R\). This part of the product
contributes \(O(\varepsilon N^2+N\log N)\).
Finally \(u_s(b)=b/2+O(b^2)\) at zero, so \(f_s\) extends
continuously there with the stated value. Riemann summation
followed by \(\varepsilon\downarrow0\) proves \eqref{eq:decay-limit}.
\end{proof}
\subsection{The unshifted cubic example}\label{sec:cubic}

In the unshifted window for \(\zeta(3)\), the valuation and decay
estimates both have closed-form constants. This is the cubic
specialization of the original argument \cite{original-singleton}, related to
Pr\'evost's remainder Pad\'e construction \cite{prevost}.
Replace \(w(x)\) by \(x^3f''(x)\) in the definition of \(\mu\),
and call the resulting measure \(\mu_3\). The Binet identity and
two integrations by parts give
\[
 \int t^e\,\dd\mu_3(t)=\frac{(-1)^e(2e+3)}2\,\mathrm B_{2e+2},
 \qquad
 \int\frac{\dd\mu_3(t)}{t+y^2}
 =y^2\zeta(3,y)-\frac1{2y}-\frac12 .
\]
Indeed, \(x^3/(x^2+y^2)=x-y^2x/(x^2+y^2)\), so the second
integral is \(y^2K''(y)\). The endpoint terms vanish as in
Lemma~\ref{lem:moments}. Use these moments and the pole
values \(i^2(X-H_{i-1}^{(3)})-1/(2i)-1/2\) in the affine
functional, and let \(F_N^{(3)}(X)\) be the determinant
in \eqref{eq:single-matrix} with \(m=0,\ R=N\).
It has degree at most \(N\) and is positive at \(\zeta(3)\).

For the polynomial quotient the cubic counterpart to
\eqref{eq:Bernoulli-tools} is
\(\frac12\Bfun_x[\frac{\dd}{\dd x}\{x^3q(-x^2)\}]\).
Thus one derivative and one Bernoulli evaluation replace
the four powers used after monic division. A nonzero
residue class costs at most three powers in the cubic
harmonic sums, and the same restriction kernel gives
the extra power on maximal classes. With the definitions
in Lemma~\ref{lem:restriction} and \(R=N\), the local
bound becomes
\[
 v_p(F_N^{(3)})\ge -(2+\epsilon)N-\min\{N,(D+1)w_p\}
 \qquad(p>3,\ p^2>4N+20).
\]
Small primes still have negligible total cost by
Lemma~\ref{lem:crude}, since both the derivative and
harmonic losses have decreased. For \(p>N\), the monomial
matrix is integral. Its cubic moments through degree
\(N-2\) are integral because the factor \(2e+3\) cancels
the first possible Bernoulli pole at \(2e+2=p-1\).
The residue-pair cancellation uses the sum of inverse
cubes in place of inverse fifth powers. Thus through
\(p=2N\) only the factorial change of basis is charged.

For \(\beta=p/N<1\), put \(q=\floor{1/\beta}\). The two
halves of the period \(1/(q+1)<\beta<1/q\) have respective
upper charges
\[
 e_3(\beta)=
 \begin{cases}
  2q+5-(q+1)(2q+1)\beta,&1/(q+1)<\beta<2/(2q+1),\\
  2q+3-q(2q+1)\beta,&2/(2q+1)<\beta<1/q .
 \end{cases}
\]
These follow by inserting \(D=2q+\epsilon\) and
\(w_p/N=1-(q+\epsilon/2)\beta+O(N^{-1})\) above. The
integral over the period is
\(5/(2q)-7/(2(q+1))+2/(2q+1)\), which sums to
\(3/2+2\log2\). For \(1<\beta<2\), the factorial profile is
\(2-\beta\), with integral \(1/2\). The bounded profile near
zero and the same prime-sum argument give an integer
clearing factor \(M_N\) with logarithmic rate at most
\(2+2\log2\).

In the analytic estimate set \(s=0\); the mass now has
\(u=(3b+1-\sqrt{1+b^2})/2\) and \(b(1)=3/4\).
Using the same monic norm argument with \(\mu_3\) in place
of \(\mu\) gives the saving
\[
 \int_0^1\left(4u\log\frac{4u}{b}
                   +2\log\frac{1+\sqrt{1+b^2}}2\right)\dd u.
\]
For its value put \(z=\sqrt{1+b^2}+b\), so that \(1\le z\le2\)
and \(u=(z+1-2/z)/2\). With \(L(z)=\log(4(z+2)/(z+1))\)
and \(J(z)=\log((z+1)^2/(4z))\), the integrand is \(4uL+2J\)
and its derivative with respect to \(u\) is \(4L\).
Integration by parts gives \(2\log6\) minus twice
\[
 \int_1^2\frac{u(z)^2}{(z+1)(z+2)}\,\dd z
 =\frac12+\log3-\frac94\log2 ,
\]
by partial fractions. The saving is therefore
\((13/2)\log2-1\). The gap \((9/2)\log2-3>0\) follows
from \(\log2>2/3\). If \(\zeta(3)=a/b\), the resulting
positive integers \(b^N M_NF_N^{(3)}(a/b)\) tend to zero.
\subsection{Pearson relations and nonvanishing}\label{sec:pearson}

A sufficiently low Hankel rank would give a finite solution
of the Pearson relation with prescribed initial moments. The
classification of the finite solutions rules out those moments
and gives the rank bound used to select a nonzero minor.

For the window argument, let $h\ge2$ be even, let $k\ge1$, and put
\[
 t=h+1,\qquad q=t+2k+2,\qquad d=t+k=h+k+1.
\]
Choose integers $b,a_1,\ldots,a_q$ satisfying
\[
 0\le a_i\le b,\qquad b\ge h+2,\qquad
 \beta=\sum_{i=1}^{q}a_i-tb\ge h+2.
\]
Repeated endpoints and endpoints equal to zero are allowed.  For a
nonzero rational normalization $\mathcal N$, define
\[
 D_a(x)=\prod_{j=-a}^{a}(x+j),\qquad
 w(x)=\mathcal N\frac{2xD_b(x)^t}{\prod_{i=1}^{q}D_{a_i}(x)}.
\]
The weight is odd and has degree $-2\beta-2k-1$ at infinity.
Its poles are integers in $[-b,b]$, of orders at most $2k+2$;
the order at zero is $2k+1$.

For $\deg P\le\beta+k-1$ and $0\le\nu\le h$, put
\[
 F_\nu(P)=\sum_{m=b+1}^{\infty}[u^\nu]
       \{w(m+u)P((m+u)^2)\}.
\]
Here $[u^\nu]$ denotes a Taylor coefficient, including the factor
$1/\nu!$.  The rational function being differentiated has degree at
most $-3$, so the required sums converge absolutely.  Write
\[
 w(x)P(x^2)=\sum_{j,\ell}\frac{c_{\ell,j}(P)}{(x-j)^\ell},
 \qquad B_\ell(P)=\sum_jc_{\ell,j}(P),
\]
and define
\[
 C_\nu(P)=-(-1)^\nu\sum_{j,\ell}c_{\ell,j}(P)
 \binom{\ell+\nu-1}{\nu}H_{b-j}^{(\ell+\nu)}.
\]
Reflection gives $B_\ell=0$ for even $\ell$, and the residue at
infinity gives $B_1=0$.  The potentially divergent $\zeta(1)$ term
therefore cancels when $\nu=0$.  Summing the remaining partial fractions
proves the exact identity
\begin{equation}\label{eq:general-zeta-support}
 F_h(P)=C_h(P)+\sum_{j=1}^{k}\binom{h+2j}{h}
             B_{2j+1}(P)\zeta(h+2j+1).
\end{equation}
Thus the support is precisely the consecutive odd arguments from $h+3$
through $h+2k+1$.  Each $B_\ell$ and $C_\nu$ is rational on rational
polynomials.  The summation boundary can be moved to $a_{\max}+1$:
every intervening integer is a zero of order $t=h+1$.

\subsubsection{The Pearson relation and independence}

With the original variable $Y=x^2$, put $z=2x$ and $X=z^2=4Y$.
Define
\[
 A(z)=(z+2b+2)^t\prod_{i=1}^{q}(z-2a_i),\qquad
 \mathcal Dp(z^2)=
 \frac{A(z)p((z+1)^2)-A(-z)p((z-1)^2)}{z}.
\]
For a functional $L$ in $Y$, its rescaling to $X$ is
$\widehat L(p)=L(p(4Y))$. This diagonal change preserves independence
and rank. We use $X$ for the rank argument and the original variable
$Y$ for the size and valuation estimates.

The polynomial $A$ has degree $2(d+1)$ and next coefficient
$2t-2\beta$.  Consequently
\[
 \deg\mathcal D(X^j)=j+d,\qquad
 \operatorname{lc}\mathcal D(X^j)=4(j-\beta+t)
 \quad(0\le j\le\beta-t-1).
\]
Put \(g(x)=w(x)/x\), an even rational function. Its quotient
under shifting \(x\) by one is \(g(x+1)/g(x)=A(2x)/A(-2x-2)\).
For a test polynomial \(p\), define
\(T_p(x)=\frac12g(x)A(-2x)p((2x-1)^2)\). Then
\begin{equation}\label{eq:pearson-telescope}
 w(x)(\mathcal Dp)(4x^2)=T_p(x+1)-T_p(x).
\end{equation}
Indeed, the shift quotient changes \(g(x+1)A(-2x-2)\) to
\(g(x)A(2x)\). For
\(\deg p\le\beta-t-1\), the right side telescopes at infinity
because \(T_p\) has degree at most \(-2\) there.
At the lower limit \(x=b+1+u\) the factor \(A(-2x)\) has a
zero of order \(t\), while \(g\) is regular. Its Taylor
coefficients through order \(h=t-1\) vanish. Thus each
\(\widehat F_\nu\) annihilates the Pearson relations.
For \(\widehat B_\ell\), sum all order-\(\ell\) Laurent
coefficients of \eqref{eq:pearson-telescope};
integer translation preserves the sum, so the result is zero.
The identity for \(F_\nu\) then gives the same result for
\(\widehat C_\nu\). In particular, the initial functionals are
\begin{equation}\label{eq:general-initial-functionals}
 B_3,B_5,\ldots,B_{2k+1},\quad C_0,C_1,\ldots,C_h .
\end{equation}

\begin{lemma}\label{lem:general-seed-independence}
The functionals in \eqref{eq:general-initial-functionals} are independent
on polynomials of degree at most $d-1$.
\end{lemma}
\begin{proof}
Take the seed with $t+1$ endpoints equal to $b$ and $2k+1$ equal to zero.
Then $\beta=b$ and the weight is proportional to
$2/(x^{2k}D_b(x))$.  On the first $k$ monomials the $B$ columns have
a nonsingular anti-triangular block, corresponding to center pole orders
$2k+1,2k-1,\ldots,3$.  Those columns vanish on the last $h+1$ monomials.

For the latter rows the rational functions are $2x^{2\ell}/D_b(x)$,
$0\le\ell\le h$.  There is a unique polynomial $Q_\ell$ in $x(x-1)$,
of degree $\ell$, such that
\[
 (x+b)Q_\ell(x)-(x-b)Q_\ell(x+1)=2x^{2\ell}.
\]
The triangular operator on that polynomial space has diagonal entries
$2(b-\ell)\ne0$.  With $R(x)=(x-b)_{2b}$, telescoping gives the tail
$Q_\ell(b+1+u)/R(b+1+u)$.  Their first $h+1$ Taylor coefficients are
independent: multiplication by $1/R$ is invertible on these jets, and
substitution of $x(x-1)$ has nonzero derivative $2b+1$ at $b+1$.
This proves seed independence.

Lowering a positive endpoint \(a_i\) by one multiplies the weight,
up to a nonzero scalar, by \(Y-a_i^2\). This precomposes
each Laurent sum and each harmonic correction with multiplication
by that polynomial. In the \(X\)-coordinate, let
\(\mathcal V=\C[X]/(\mathcal D1)\), represented by polynomials
of degree \(<d\). The degree-\(d\) coefficient is nonzero
since \(\beta>t\), so the relation \(\mathcal D1\) identifies
the \(d\)th moment for every functional in the initial space.
The restriction vector for each new functional is the old
one composed with multiplication by \(X-4a_i^2\) on
\(\mathcal V\), up to an overall nonzero scalar.
This linear map is invertible because
\[
 (\mathcal D1)(4a_i^2)=-\frac{A(-2a_i)}{2a_i}\ne0.
\]
Indeed $0<a_i\le b$ and all other endpoints are nonnegative.
Connect both the seed and the desired tuple to the all-$b$ tuple by
raising endpoints.  Along the reverse paths $\beta$ never falls below
the respective final value, so every transformation is legitimate.
\end{proof}

\subsubsection{Finite Pearson solutions and their restrictions}

A functional is finite if a nonzero polynomial annihilates it under
multiplication. By the Chinese remainder theorem, it is a finite sum of
evaluations and derivatives at finitely many points. We call each such
local functional a jet. A finite Pearson solution $U$ satisfies
\[
 U(f(-z))=-U(f(z)),\qquad U(A(z)p((z+1)^2))=0
 \quad(p\in\mathbb C[X]).
\]
Its induced functional in $X$ is $P\mapsto U(zP(z^2))$.

\begin{proposition}\label{prop:general-finite-restrictions}
The finite solution space has dimension $(q-1)/2=k+h/2+1$.
On degrees at most $d-1$, its induced functionals span exactly
\[
 \widehat B_3,\widehat B_5,\ldots,\widehat B_{2k+1},
 \quad\widehat C_1,\widehat C_3,\ldots,\widehat C_{h-1}.
\]
In particular, this space contains no
$\widehat C_h+\sum_j c_j\widehat B_{2j+1}$.
\end{proposition}
\begin{proof}
The second equation says that $AU$ is odd under $z\mapsto-2-z$,
since the polynomials $p((z+1)^2)$ exhaust the invariants of this
reflection. Composing with $z\mapsto-z$ propagates support by two.
A finite chain starts at $-a$ and ends at $a^\prime$ for roots
$a,a^\prime$ of $A$ with $a+a^\prime\ge0$. Any pair involving
$-2b-2$ has negative sum. Thus every chain lies on the even
integers between $-2a_{\max}$ and $2a_{\max}$.

Write $\Lambda_j$ for the jet at $2j$, in coordinate $u=z-2j$.
Its propagation equation is
\[
 A(2j+u)\Lambda_j=A(-2j-2-u)\Lambda_{j+1}.
\]
For $0\le j<a_{\max}$ the right factor is a unit.  The center jet
therefore determines all jets.  Termination is equivalent to
$u^q V(u)\Lambda_0=0$ for a unit $V$: the cumulative product of the
left factors has exactly $q$ zeros, counted with endpoint multiplicity.
An endpoint equal to zero contributes at $j=0$.  If $a_{\max}=b$,
one uses the final termination equation rather than inverting its
right factor.  Oddness thus permits precisely center jet orders
$1,3,\ldots,q-2$, proving the dimension claim, including repeated and
zero endpoints.

Residues of the even weight $w(z/2)/z$ against the local even germs
$1,u^2,\ldots,u^{2k}$ give the $B_1,B_3,\ldots,B_{2k+1}$ directions.
Additional solutions use the periodic kernels
$(\pi/2)^{2j}\csc^{2j}(\pi z/2)$, $1\le j\le h/2$.
Their distinct highest center jet orders are, respectively,
$2k+1,2k-1,\ldots,1$ and $2k+3,\ldots,2k+h+1=q-2$;
therefore they form a basis of all finite solutions.

Residue summation on expanding rectangles identifies the additional
restrictions as triangular combinations of $F_1,F_3,\ldots,F_{h-1}$,
with nonzero diagonal coefficients, since the external residues double
by reflection and the principal parts have even orders $2,4,\ldots,h$.
Rational decay on vertical sides at half-integers and exponential
kernel decay on horizontal sides justify the limiting integrals.  Every interior integer must
be included, even where $w$ is regular.  Intervening exterior residues
vanish because $t=h+1$ exceeds the kernel pole orders.  Partial fractions
replace these odd $F$ directions by the corresponding odd $C$
directions modulo the $B$ directions.  Finally $B_1=0$, and
Lemma~\ref{lem:general-seed-independence} proves the stated span and
exclusion.
\end{proof}

\subsubsection{Uniform nonvanishing of large minors}

The following truncated Hankel lemma retains the degree drop that
can occur at infinity.

\begin{lemma}\label{lem:general-short-annihilator}
Let $L$ be a nonzero functional through degree $2m$, and suppose its
middle Hankel matrix has rank $r\le m$.  There exist a nonzero
polynomial $p$ of degree $s\le r$ and a functional $\widetilde L$
on all polynomials, annihilated by $p$, agreeing with $L$ through
degree $2m-r+s$.  When $s=0$, this is the zero functional.
\end{lemma}
\begin{proof}
Homogenize the moments to the binary form
$\sum_{j=0}^{2m}\binom{2m}{j}L(X^j)U^{2m-j}V^j$.
The ideal of homogeneous differential operators annihilating this binary
form is a complete intersection with generator degrees $e,2m+2-e$,
where $e\le m+1$ \cite[Proposition~1.7]{brambilla-stagliano}.
The Hilbert function in degree $m$ is $e$, and it also equals the rank
of the middle Hankel matrix by the divided-power normalization.
Hence $e=r$. Dehomogenizing its first generator gives
$p=\sum_{j=0}^{s}p_jX^j$, $s\le r$, with
$\sum_{j=0}^{s}p_jL(X^{j+\ell})=0$ for $0\le\ell\le2m-r$.
Extend the first $s$ moments by this recurrence.  It forces agreement
through $2m-r+s$.  For $s=0$ the displayed equations directly give
the asserted agreement with the zero functional.
\end{proof}

\begin{theorem}\label{thm:general-square-rank}
Put $\kappa=\lfloor d/2\rfloor=\lceil(h+k)/2\rceil$.
For arbitrary $c_j\in\mathbb C$, let
$L=C_h+\sum_{j=1}^{k}c_jB_{2j+1}$.
If $m\ge\kappa$ and $2m\le\beta+k-1$, then
\[
 \operatorname{rank}(L(Y^{i+j}))_{0\le i,j\le m}
       \ge m+1-\kappa.
\]
\end{theorem}
\begin{proof}
Work with $\widehat L$ in coordinate $X$ and suppose its rank
$r\le m-\kappa$.  Apply Lemma~\ref{lem:general-short-annihilator}.
The extension agrees through all initial $d$ moments because
$2m-r+s\ge m+\kappa\ge d-1$. Independence excludes $s=0$.
Define
\[
 U(f)=\widetilde L\left(\frac{f(z)-f(-z)}{2z}\right),
\]
reading the quotient as a polynomial in $X=z^2$.
It factors through $\mathbb C[z]/(p(z^2))$, of dimension $2s$.
For $0\le j<2s$, the Pearson relation is inherited since
\[
 \deg\mathcal D(X^j)\le2s+d-1\le2m-r+s,
 \qquad 2m-r-s\ge2(m-r)\ge2\kappa\ge d-1.
\]
These degrees also lie in the permitted original Pearson range.
For $W(p)=U(A(z)p((z+1)^2))$ one has $2W(p)=\widetilde L(\mathcal Dp)$.
Cayley--Hamilton for multiplication by $(z+1)^2$ on the quotient
extends the vanishing of $W(X^j)$ to every $j$.  Thus $U$ is a finite
Pearson solution agreeing with $\widehat L$ on the initial $d$
moments, contradicting Proposition~\ref{prop:general-finite-restrictions}.
\end{proof}

\subsection{Upper and lower estimates for the same minor}\label{sec:window-estimates}

In the applications let \(M=b=100n\), \(a_i=A_i n\), with the
\(A_i\) in descending order and the first \(t\) equal to \(A_1<100\).
Choose the normalization of the weight to be
\begin{equation}\label{eq:normalization}
 \mathcal N_n=\frac{\prod_{i=t+1}^q(2a_i)!}
                    {\prod_{i=1}^t((M-a_i)!)^2}.
\end{equation}
Write \(C=\beta/(2M)\), \(N=\floor{\beta/2}+1\),
\(\kappa=\floor{d/2}\), and \(K=N-\kappa\). In the original
variable \(Y=x^2\), the arithmetic basis is
\begin{equation}\label{eq:E-basis}
 E_0(Y)=1,\qquad E_i(Y)=2P_i(Y)\quad(i\ge1).
\end{equation}
It is integer-valued on the square of every integer by
\eqref{eq:central}. The matrix of \(F_h\) on \(E_0,\ldots,E_{N-1}\)
has rank at least \(K\) by Theorem~\ref{thm:general-square-rank}.
Thus there are index sets \(I,J\), each of size \(K\), for which
\begin{equation}\label{eq:pearson-minor}
 \Delta_n=\det\bigl(F_h(E_i E_j)\bigr)_{i\in I,\,j\in J}\ne0 .
\end{equation}
Under simultaneous rationality, \(\Delta_n\) is rational.
The estimates for the analytic upper rate \(\mathcal A\) and the
arithmetic lower rate \(\mathcal P\) apply to this same minor
in \(Y\), with the normalization in \eqref{eq:normalization}.
Both estimates hold for every choice of \(I,J\) of size \(K\).

\subsubsection{The contour upper bound}

Let \(\eta>0\) be the slope of the rays
\(M+\tfrac12+(\eta\pm i)v\), \(v\ge0\). The kernel
\[
 K_{h+1}(z)=\frac{1}{h!}
           \left(\frac{\dd}{\dd z}\right)^h(\pi\cot\pi z)
\]
has principal part \((z-m)^{-h-1}\) at every integer \(m\).
The residue theorem gives \(F_h(P)\), up to an orientation
sign, as the integral of \(w_n(z)P(z^2)K_{h+1}(z)/(2\pi i)\)
on the two rays. To see this, truncate the rays and close to
the right along horizontal segments and a half-integer
vertical line. Rational decay of degree at most \(-3\)
and the cotangent estimates make these extra integrals
vanish. On the rays \(|K_{h+1}|\ll e^{-2\pi v}\), by the
exponential formula for cotangent and compactness near the
starting half-integer.

Put \(\alpha_i=a_i/M\), \(z_y=1+(\eta+i)y\),
\(Z_y=z_y^2\), and \(f(u)=u\log u-u\), with \(f(0)=0\).
The logarithm of the normalized root product is governed by
\begin{align}
 S&=\sum_{i=t+1}^q f(2\alpha_i)-2\sum_{i=1}^t f(1-\alpha_i),
                                                        \notag\\
 G(y)&=S+t\int_{-1}^1\log|z_y+x|\,\dd x
                -\sum_{i=1}^q\int_{-\alpha_i}^{\alpha_i}
                                    \log|z_y+x|\,\dd x .
 \label{eq:ray-potential}
\end{align}
Stirling's formula in \eqref{eq:normalization} contributes
\(2\beta\log M\), which cancels the leading scale factor
of the root products. Monotone integral comparison gives
\[
 \log|w_n(M+\tfrac12+M(\eta+i)y)|
       \le MG(y)+O(\log M+\log(1+y))
\]
uniformly for \(y\ge0\). The denominator integrals start
at positive real separation \(1-\alpha_i\). For the numerator
endpoint \(x=-1,\ y=0\), the first half cell is handled by
integrating \(\log(x+1)\), with error \(O(\log M)\).

For each contour certificate take finitely many centers
\(\xi_\ell\in\Q+i\Q\), a positive rational cutoff \(\tau\), and
nonnegative piecewise affine masses \(\mu_\ell(s)\) for
\(0\le s\le C\), with \(\sum_\ell\mu_\ell(s)=s\). Define
\[
 \mathcal K_\ell(y)=\log\max(|Z_y-\xi_\ell|,\tau)
                  +\log\max(|Z_y-\overline{\xi_\ell}|,\tau).
\]
For degree \(j\), take
\(m_\ell=\floor{M\mu_\ell(j/M)/2}\). Form a monic polynomial in
\(Y\) from the blocks
\[
 ((Y-M^2\xi_\ell)^{m_\ell}-(M^2\tau)^{m_\ell})
 ((Y-M^2\overline{\xi_\ell})^{m_\ell}-(M^2\tau)^{m_\ell}).
\]
A block with \(m_\ell=0\) is interpreted as \(1\). The
remaining, bounded number of roots are placed at \(M^2\)
to give degree \(j\). Divide by \((2j)!\) and call the
result \(\widetilde E_j\).
For a piecewise affine function \(V\) satisfying
\begin{equation}\label{eq:majorant}
 G(y)-2\pi y+\sum_\ell\mu_\ell(s)\mathcal K_\ell(y)\le V(s)
 \qquad(0\le s\le C,\ y\ge0)
\end{equation}
with a uniform linear decrease in \(y\) on the tail of the
left side, we obtain
\begin{equation}\label{eq:Pearson-upper}
 \limsup_{n\to\infty}M^{-2}\log|\Delta_n|
 \le \mathcal A:=\int_0^C V(s)\,\dd s-2C^2\log(2C)+3C^2 .
\end{equation}

Indeed, \(|u^m-v^m|\le2\max(|u|,|v|)^m\) bounds the squared
norm of \(\widetilde E_j\) in the total variation measure of
the contour integral. Its logarithm is at most
\[
 4j\log M-2\log((2j)!)+MV(j/M)+O(\log M).
\]
The cutoff \(\tau>0\) makes rounding and the half-unit
displacement in the original rays contribute \(O(1)\) on
compact \(y\)-intervals, and bounded-degree filler factors
contribute \(O(1+\log(1+y))\). On the tail the logarithm
of the scaled displacement contributes \(O(1)\), since
distance to any fixed center grows as \(y^2\). The linear
decay makes the integral of the remaining polynomial factor
bounded by a power of \(M\). The integral Cauchy--Binet
identity and Cauchy--Schwarz bound a minor by the selected
row and column norms. Omitting \(\kappa\) indices on either
side changes the sum of the explicit bounds by \(o(M^2)\).
Stirling and Riemann summation use
\(\int_0^C[-4s\log(2s)+4s]\,\dd s=-2C^2\log(2C)+3C^2\).

To transfer the estimate to \eqref{eq:E-basis}, rescale
\(Y=M^2Z\) and consider the monic versions of both bases. All
their roots lie in a fixed disk. A coefficient of degree
drop \(j\) is bounded by \((NR_0)^j\) for some fixed \(R_0\),
and the inverse triangular change has the same bound with
\(2NR_0\) by summing the compositions of \(j\).
Restoring the scaling and factorials gives entries of size
\(\exp(O(M\log M))\) for the transition and its inverse. Its
diagonal is \(1,2,\ldots,2\), so Jacobi's complementary-minor
identity bounds its \(K\)-minors using only \(\kappa\)-minors
of the inverse. A double Cauchy--Binet expansion loses
\(\exp(o(M^2))\) and proves \eqref{eq:Pearson-upper} for
\(\Delta_n\).

The continuum condition \eqref{eq:majorant} reduces to a finite
set of inequalities as follows. For \(y>0\) use the primitive
\[
 \int\log|u+iy|\,\dd u
 =\frac u2\log(u^2+y^2)-u+y\arctan(u/y)
\]
in \eqref{eq:ray-potential}, with continuous values at \(y=0\).
To bound a whole cell \([l,u]\subset[0,5]\) of width \(d_y\),
first bound \(G(u)-2\pi u\) from above. For any
\(x\in[-1,1]\) the derivative of \(\log|z_y+x|\) is
\[
 \frac{\eta(1+\eta y+x)+y}{(1+\eta y+x)^2+y^2}.
\]
It is nonnegative. For a denominator interval, integrating its
first term gives the upper bound
\(\eta\log((1+\alpha_i)/(1-\alpha_i))\), by dropping \(y^2\) in
the denominator and comparing at \(y=0\). The second integrates
to a difference of arctangents of positive arguments and is at
most \(\pi/2\). The numerator term is increasing. It follows
that the upper bound over the cell is the upper value at \(u\)
plus
\[
 \left(\eta\sum_i\log\frac{1+\alpha_i}{1-\alpha_i}
                         +(q/2+2)\pi\right)d_y .
\]
For each center \(\xi\) use
\[
 |Z_y-\xi|\le
    \max\{|Z_l-\xi|,|Z_u-\xi|\}+\frac{1+\eta^2}{4}d_y^2 .
\]
This follows by comparing \(Z_y\) to the linear interpolation
of its endpoint values: the difference is
\((\eta+i)^2(y-l)(y-u)\). The endpoint distances can be bounded
by rational square-root ceilings, and the maximum with \(\tau\)
is used before taking the logarithm. These computations give
an upper bound for each \(\mathcal K_\ell\) throughout the
cell. The resulting expression at any degree knot is an upper
enclosure because all the masses are nonnegative.

In the applications the interior knots are
\(s_j=C(2j+1)/80\), \(0\le j<40\). At each \(s_j\) a rational
probability vector \(w^{(j)}\) gives
\(\mu_\ell(s_j)=s_jw_\ell^{(j)}\).
All masses vanish at zero, and at \(C\) the last probability
vector is used. Interpolation of the masses makes both sides
of \eqref{eq:majorant} affine between successive knots.
Consequently the verification on all contour cells need only
be made at the \(42\) knots. The integral of \(V\) is then
its exact trapezoidal sum.
For the slope-\(3/5\) certificates a sufficient tail bound
for \(y\ge5\), with \(R_1\) bounding the radii
\(|\xi_\ell|+\tau\) and the filler root in the scaled plane, is
\begin{equation}\label{eq:slope-tail}
 S+\frac{t+\sum_i\alpha_i^3}{72}+\frac{2CR_1}{25}
       -10\pi-2\pi(y-5).
\end{equation}
To obtain it, expand the symmetric logarithmic integrals
in \eqref{eq:ray-potential} about \(z_y\). For \(|x|\le1\)
and \(y\ge5\), the paired remainder is bounded by
\(x^2/(|z_y|^2-1)\) on \(0\le x\le1\).
The leading term of \(G\) is \(S-4C\log|z_y|\), and the
basis contributes at most \(4s\log|z_y|+2sR_1/|z_y|^2\).
Use \(|z_y|\ge y\) and \(s\le C\) to get
\eqref{eq:slope-tail}. Section~\ref{sec:fortyone} gives the
bound used for slope \(2\).

\subsubsection{The lower bound from prime valuations}

Assume the \(k\) target values are rational and let \(Q\) clear
their denominators. In \eqref{eq:general-zeta-support} one may
use the harmonic sums cut off at \(a_1-j\) because the
intervening Taylor coefficients vanish. In the partial-fraction
sum replace the zeta coefficient at each missing exponent by
zero, using \(B_1=0\) and the vanishing of the even \(B_\ell\).
The order-\(\ell\) Laurent coefficient at \(j\) is consequently
weighted by
\(\binom{\ell+h-1}{h}\bigl(\gamma_{\ell+h}
-H_{a_1-j}^{(\ell+h)}\bigr)\), with \(\gamma_s=\zeta(s)\)
on the target window and \(0\) elsewhere.

For primes above the square root of a fixed linear bound on
all factorial arguments and harmonic indices, no higher powers
enter the following counts. For an opposite pair of nonzero
residue classes represented by \(c\) modulo \(p\), put
\begin{align}
 \nu_p&=v_p(\mathcal N_n),&
 c_a(c)&=\floor{(a+c)/p}+\floor{(a-c)/p}+1,\notag\\
 \lambda_c&=\nu_p+t c_M(c)-\sum_i c_{a_i}(c),&
 b_c&=\sum_{i=t+1}^q c_{a_i}(c).
 \label{eq:local-counts}
\end{align}
The local functional factors through finite Taylor jets in \(Y\)
at its actual pole nodes, with total length \(b_c\). The
opposite classes correspond to the same \(Y\)-residue and
each squared node is counted once. Call the class good if
\(p>a_1+j_{\max}\), where \(j_{\max}\) is its largest absolute
pole. Its harmonic corrections are then integral at \(p\).

Translate \(x=\pm c+pu\). The weight has scaled valuation
at least \(\lambda_c\) and the numerator factor
\((x^2-c^2)^{i+j}\) contributes \(i+j\) powers.
The order-\(\ell\) coefficient gains \(\ell\) powers
when returned to the original variable. Harmonic sums
cost at most \(\ell+h\), or nothing in a good class,
giving entry lower bounds \(\lambda_c+i+j-h\) and
\(\lambda_c+i+j+1\), respectively. In a good class
with one squared node the other factors of the canceled
denominator are units, and every integral-basis entry is
also bounded below by \(\nu_p\). This argument is used for
all sufficiently large \(n\); its primes are then prime to \(Q\).

For an \(m\)-minor the two index sets each give a sum of translated
monomial degrees at least \(m(m-1)/2\). Integral basis change by
Cauchy--Binet transfers these bounds. Thus the valuation is at least
\begin{equation}\label{eq:class-cost}
 g_c(m)=
 \begin{cases}
 m^2+(\lambda_c-t)m,&\text{class not good},\\
 m^2+\lambda_cm,&\text{good, more than one node},\\
 \max\{m^2+\lambda_cm,\nu_pm\},&\text{good, one node},
 \end{cases}
 \qquad 0\le m\le b_c.
\end{equation}
Larger minors vanish. Expand the determinant of the sum
of local matrices by class and group rows by Laplace
expansion. For any integer \(T\) set
\(H_c(T)=\max_{0\le m\le b_c}\{Tm-g_c(m)\}\) over integers.
Since the chosen class sizes sum to \(K\), the lower bound
before boundary allowances is \(TK-\sum_c H_c(T)\).
Subtract the factorial cost
\(\sum_{i\in I}v_p((2i)!)+\sum_{j\in J}v_p((2j)!)\) once,
using the full index set to bound it from above. The
class \(c=0\) and class boundaries are handled by the
coarse allowances of the finite checks.

\subsubsection{From the finite arithmetic data to a prime sum}

We give the precise inequalities used to pass from individual
classes to an interval of primes. Write \(u=p/M,\ v=c/M\),
and let \((l_j,u_j]\) be a cell in \(u\). Partition
\([0,u_j/2]\) by rational endpoints into residue intervals
\([a_B,b_B]\); the actual range \(0\le v\le u/2\) is contained
there. With \(\alpha\) running through \(1,\alpha_1,\ldots,\alpha_q\),
store integer bounds \(L_\alpha^\pm,U_\alpha^\pm\) satisfying
\begin{equation}\label{eq:corners}
  L_\alpha^\pm u\le\alpha\pm v
            \le(U_\alpha^\pm+1)u
       \qquad (u,v)\in\{l_j,u_j\}\times\{a_B,b_B\}.
\end{equation}
Both differences are affine, so the inequalities hold throughout
the box. The right inequality is strict for \(v\) in its open
interior, because its \(v\)-coefficient is nonzero. Thus
\(c_\alpha^-=L_\alpha^++L_\alpha^-+1\) and
\(c_\alpha^+=U_\alpha^++U_\alpha^-+1\) bound the centered
count. Legendre's formula gives a uniform lower bound
\(\nu^-\le\nu_p\) by endpoint bounds for the factorial floors.
For a whole box one can therefore use capacity
\(\sum_{i>t}c_{\alpha_i}^+\) and lower weight
\(\nu^-+t c_1^--\sum_i c_{\alpha_i}^+\).

To verify when the harmonic losses disappear, let
\(\alpha_*=\alpha_{t+1}\), the largest uncanceled pole radius.
In the class \(c\), the possible pole positions in scaled
coordinates have the form \(v+au\), where
\(-U_{\alpha_*}^+\le a\le U_{\alpha_*}^-\).
Thus the good-class flag is justified by the two inequalities
\[
 \alpha_1+v+U_{\alpha_*}^- u\le u,\qquad
 \alpha_1-v+U_{\alpha_*}^+ u\le u
\]
at every corner. The inequalities are strict in the open
residue interval. If
\(U_{\alpha_*}^++U_{\alpha_*}^-\le0\), a nonempty class
has a single node. Both flags may be omitted whenever
their sufficient conditions fail. This gives a lower box
cost \(g_B\) by \eqref{eq:class-cost} for every interior class.

For the price \(T_j\) in this cell, the checker bounds
\(T_jm-g_B(m)\) by a nonnegative integer \(H_B\) for
every integer \(m\) up to the box capacity. When the
cost is quadratic, it suffices to test the integer
endpoints and the integers nearest the vertex. If the
cost is the maximum of a quadratic and an affine
function, the expression is concave quadratic or
affine on either side of their nonzero crossing.
Checking the adjacent integers at that crossing covers
the additional case. Thus no optimization of the price
is needed to check its certificate.

There are at most \(M(b_B-a_B)+1\) interior residues
per box. Boundary residues, including zero, are charged
a fixed amount each: on a fixed cell bounded away from
zero the pole counts, factorial floors, jet lengths, and
price are bounded. At \(c=0\) this follows by counting
the multiples of \(p\) in the product and using
\(v_p(j)\) and \(v_p(-j)\) separately in the squared
coordinate. The saved predicates include an explicit
penalty \(10^{12}\), which suffices for the families
here. Thus the total box penalty is at most
\(M\sum_B (b_B-a_B)H_B+O(1)\) on the cell.
For the factorial term put \(j_0=\floor{2C/l_j}\).
At level \(a\), the number of full-set indices
with \(2i\ge ap\) is at most \(CM-ap/2+1\) for
\(1\le a\le j_0\), with zero indices when \(ap>2CM\).
Since \(p>l_jM\), this gives the upper bound
\[
  M\left(2Cj_0-\frac{l_j j_0(j_0+1)}2\right)+2j_0
\]
on the two full factorial charges together. Combining these
inequalities with \(K=CM+O(1)\) shows that it suffices to
check the rational inequality
\begin{equation}\label{eq:prime-cell-lower}
 L_j\le T_jC-\sum_B(b_B-a_B)H_B
                  -2Cj_0+\frac{l_j j_0(j_0+1)}2 .
\end{equation}
Then \(v_p(\Delta_n)\ge ML_j-O(1)\) for all primes
in the cell and all selected nonzero minors, with a
constant independent of \(n\). This certificate uses
corner inequalities throughout the boxes, including
on the right end of the prime cell.

At every prime a crude bound for an entry is
\(-\,(2q+h+6)\floor{\log_p X_n}-v_p(Q)\), with \(X_n\) a
fixed linear upper bound on the relevant integers.
Indeed, after scaling at a pole by \(p^{\floor{\log_p X_n}}\),
the weight loses at most \(2q\) per prime-power level:
the main root counts cancel the normalization floors in
\eqref{eq:normalization}, and only their bounded errors remain.
Each \(E_i(x^2)\) contributes at most three per level by its
factorial expression, and the Laurent gain cancels the
pole order in the harmonic loss, leaving \(h\). For primes
remaining above the checked range, all these counts are
units apart from the fixed denominator. For primes below
the first cell, say \(p\le\varepsilon M\), higher prime
powers contribute \(o(M^2)\) in the sum, since
\(\sum_{p^a\le X_n,\ a\ge2}\log p=o(M)\). The denominator
cost is at most \(K\log Q=O(M)\).

The product formula for \(\Delta_n\in\Q^\times\) is
\(\log|\Delta_n|=\sum_p v_p(\Delta_n)\log p\).
Using the prime number theorem in each of the finitely many
cells gives
\begin{equation}\label{eq:Pearson-lower}
 \liminf_{n\to\infty}M^{-2}\log|\Delta_n|
 \ge \mathcal P:=\sum_j(u_j-l_j)L_j-(2q+h+6)C\varepsilon .
\end{equation}
A certified strict inequality \(\mathcal P>\mathcal A\)
between \eqref{eq:Pearson-lower} and \eqref{eq:Pearson-upper}
therefore proves that the window contains an irrational value.
\Needspace{12\baselineskip}
\section{The irrationality of \texorpdfstring{$\zeta(5)$}{zeta(5)}}\label{sec:singleton}

\subsection{The factorial-window proof}\label{sec:single-proof}
\begin{theorem}\label{thm:single}
The real number \(\zeta(5)\) is irrational.
\end{theorem}

\rowtitle{Choice of window}
Take \(m=N/20,\ R=5N/4\), and use all \(r=6N/5\) rows and columns
of \eqref{eq:single-matrix} with indices \(m,\ldots,R-1\).
There are \(N\) simple poles in the defining integrands.
The roots shared by the window polynomials are \(-a^2\)
for \(0\le a<m\). They remove the pole terms with \(1\le i<m\).
At the remaining poles their value contributes the two
extra local powers in Lemma~\ref{lem:common-roots}.
The polynomial quotient contributes even when a pole
term vanishes. This is the reason the same restriction
map in Lemma~\ref{lem:restriction} controls both parts
of the functional.

Here are the arithmetic and analytic comparisons for this
window, with the finite inequalities stated separately from
the determinant estimates.

\begin{proposition}\label{prop:single-arithmetic}
For the window \eqref{eq:single-params},
\begin{equation}\label{eq:single-A}
 \limsup_{N\to\infty}N^{-2}\log Q_N
 \le C_{\mathrm{arith}}
 =\frac{36}{5\cdot512}+\frac{33853132329}{12500000000}
      +\frac{901}{600}+\frac{19}{16}
 =\frac{202930490737}{37500000000}<5.412 .
\end{equation}
\end{proposition}
\begin{proof}
Let \(N=20n\). For \(p\le100(\floor{\sqrt n}+1)\) apply
Lemma~\ref{lem:crude}. Up to \(p=N/512\) the remaining primes
satisfy Lemma~\ref{lem:restriction}, and its bound of \(6r\)
per prime contributes at most \(6\delta/512\) by the prime
number theorem. For \(\beta=p/N\) in the middle range, write
\[
 q=\floor{1/\beta},\quad \theta=1/\beta-q,\quad
 \epsilon=\floor{2\theta},\quad D=\floor{2\rho/\beta}.
\]
The limiting upper charge from \eqref{eq:rank-valuation},
divided by \(N\), is
\[
 (4+\epsilon)\delta+
        \min\{\delta,(D+1)\beta(\theta-\epsilon/2)\}.
\]
The 3060 rational cells on \([1/512,9/20]\) have a checked
piecewise affine majorant with integral at most the second
term of \eqref{eq:single-A}. See the
\hyperref[sec:replay]{Electronic supplement} for the certificate.

On \(9/20<\beta<1\), add the charge of \eqref{eq:basis-monomial}
to the bound \eqref{eq:root-bound}. The factorial charge is
\[
 2D\rho-\beta D(D+1)/2-2\delta q.
\]
The remaining profile is \(7(1-\beta)+(3/2-2\beta)_+\)
on \(9/20<\beta<1/2\), using a weaker bound that discards the
common-root gain there. For \(1/2<\beta<1\) subtract
\(2\{\min(s,1-\beta)+(1+s-2\beta)_+\}\).
The resulting upper bound on \(9/20<\beta<1\) has integral
\(901/600\).
Above \(\beta=1\), \(H\) is integral and only the factorial
charge remains. Swapping the two integrals in
\(2\int_1^\infty\int_s^\rho \floor{2x/\beta}\,\dd x\,\dd\beta\)
gives \(2\int_s^\rho\{(2x-1)_++(x-1)_+\}\,\dd x=19/16\).

In each fixed cell the local charge is \(N\) times its
limiting affine bound plus \(O(1)\), away from the finitely
many floor changes. Charge the \(O(1)\) possible nearby prime
integers at each change separately, at total cost
\(O(N\log N)\). The prime number theorem and partial summation
give \(N^{-2}\sum_p Ne(p/N)\log p\to\int e(\beta)\,\dd\beta\)
for each fixed, compactly supported piecewise affine profile
\(e\), including its signed parts. Above \(2R\) all
coefficients are integral. Summing the signed upper charges
for \(-v_p(F_N)\) proves the estimate.
\end{proof}

The table splits \(9/20<p/N<1\) into the intervals used
for the valuation bound. The second column includes the
factorial term.

\begin{center}
\begin{tabular}{@{}ll@{}}
\toprule
Interval for \(\beta=p/N\) & Upper charge divided by \(N\) in the limit\\
\midrule
\((9/20,\,1/2)\)  & \(81/5-24\beta\)\\
\((1/2,\,21/40)\) & \(139/10-15\beta\)\\
\((21/40,\,5/8)\) & \(16-19\beta\)\\
\((5/8,\,3/4)\)   & \(27/2-15\beta\)\\
\((3/4,\,5/6)\)   & \(12-13\beta\)\\
\((5/6,\,19/20)\) & \(19/2-10\beta\)\\
\((19/20,\,1)\)   & \(38/5-8\beta\)\\
\bottomrule
\end{tabular}
\end{center}

For the middle range, the partition starts at \(1/512\)
and ends at \(9/20\). It is cut at changes of \(q,\epsilon,D\)
and at crossings of the two branches of the minimum.
For example, on a cell \((a,b)\) the first and third floor
equalities are certified by
\[
 qb\le1\le(q+1)a,\qquad
 Db\le2\rho\le(D+1)a .
\]
The condition for \(\epsilon\) compares \(2/\beta\) with
\(2q+1\) using the appropriate endpoint. The remaining
affine branch is selected by checking the inequality with
\(\delta\) at the appropriate endpoint as well. If
\(e(\beta)=c+d\beta\) is this branch, the cell contributes
\((b-a)(c+d(a+b)/2)\). Each contribution is rounded upward
to a multiple of \(10^{-12}\). The \(3060\) comparisons,
in \(24\) groups, give the middle term in
\eqref{eq:single-A} after exact rational addition.

\rowtitle{The analytic integral}
Write \(g=-f_s\) and \(C_{\mathrm{an}}=\int_0^\delta g(u)\,\dd u\).
The profile in \eqref{eq:single-profile} gives
\[
 f_s'(u)=4\log\frac{b_s(u)}{4(s+u)} .
\]
With \(v=s+u_s(b)\) one has \(v>b\) and
\[
 2(v-bu_s'(b))=1-\frac1{\sqrt{1+b^2}}+
                   \frac{2s^2}{\sqrt{s^2+b^2}}>0 .
\]
It follows that \(f_s'<0\) and \(f_s''>0\) on \((0,\delta]\).
Hence \(g\) is positive and concave on \([0,\delta]\).
Use the knots
\[
 b_j=\frac{96156889}{10^8}\frac{j}{2048},\qquad
 u_j=u_s(b_j),\qquad 0\le j\le2048 .
\]
The last \(u_j\) is less than \(\delta\), as checked by rational
square-root bounds. Concavity gives the lower trapezoidal estimate
on each interval \([u_{j-1},u_j]\).

We enclose square roots and logarithms by rational bounds at each knot.
For a nonnegative rational \(x\), with \(M_0=10^{30}\) and
\(a=\operatorname{isqrt}(\floor{xM_0^2})\), the bounds
\(a/M_0\le\sqrt x\le(a+1)/M_0\) follow by squaring.
Logarithms are bounded from below by the positive series
\[
 \log x=2\sum_{k\ge0}\frac{z^{2k+1}}{2k+1},\qquad
 z=\frac{x-1}{x+1},\qquad 1\le x\le2 .
\]
Use the first \(24\) terms with downward rounding. Larger arguments
are reduced by powers of two. All three logarithms in
\[
 g(u)=4u\log\frac{4(s+u)}b
      +4s\log\frac{4(s+u)}{s+\sqrt{s^2+b^2}}
      +2\log\frac{1+\sqrt{1+b^2}}2
\]
are nonnegative, since \(s+u>b\) and \(s+u>\sqrt{s^2+b^2}\)
for \(b>0\). Thus lower bounds for the prefactors and numerators,
and an upper bound for the second denominator, give a lower bound
\(g_j^-\) at every knot. At \(u=0\) use \(g(0)=4s\log2\).
If \(u_j^-\le u_j\le u_j^+\) are the rational enclosures, the
certificate checks the strict ordering \(u_j^->u_{j-1}^+\) and
evaluates
\[
 L=\sum_{j=1}^{2048}\frac{u_j^- -u_{j-1}^+}{2}
                  (g_{j-1}^-+g_j^-)
     >\frac{54133705070}{10^{10}}.
\]
The omitted terminal integral is positive. This proves
\(C_{\mathrm{an}}\ge L>5.4133705070\) using the verified grid.
The arithmetic and analytic bounds thus give
\begin{equation}\label{eq:single-gap}
 C_{\mathrm{an}}-C_{\mathrm{arith}}>\frac{137}{100000}.
\end{equation}

\begin{proof}[Proof of Theorem~\ref{thm:single}]
Suppose \(\xi=a/b\) with \(a,b\in\Z\) and \(b>0\).
By \eqref{eq:primitive}, \(Q_NF_N\in\Z[X]\), and
\(\deg F_N\le r\). Hence \(b^rQ_NF_N(a/b)\) is an integer,
which is positive by the Gram representation. Its logarithm,
divided by \(N^2\), has limsup at most
\(C_{\mathrm{arith}}-C_{\mathrm{an}}\), by
Propositions~\ref{prop:single-arithmetic} and
\ref{prop:single-decay}, because \(r\log b=O(N)\).
Equation \eqref{eq:single-gap} therefore forces the positive
integer to tend to zero.
\end{proof}

\rowtitle{Formal verification}
The companion Lean 4.33.1 development \cite{singleton-lean}
proves Theorem~\ref{thm:single} as \path{Zeta5.irrational_zeta_five}.
Its audited transitive axiom set is
\texttt{propext}, \texttt{Classical.choice}, and \texttt{Quot.sound}.
The Lean kernel checks the fixed-cutoff arithmetic assembly and
the analytic grid. The \hyperref[sec:replay]{Electronic supplement}
describes the rational witness tables and pinned dependencies.

\subsection{Comparison with the September 2026 preprint}\label{sec:fauzan}

The argument in Fauzan's preprint \cite{fauzan} uses the same affine
moment functional. In the notation of
\eqref{eq:J}, the pole value can also be written
\[
 i^4(X-H_i^{(5)})-\frac14+\frac1{2i}.
\]
The equality follows from \(H_i^{(5)}-H_{i-1}^{(5)}=i^{-5}\).
Both proofs use the positive measure from Lemma~\ref{lem:moments}.
Positivity gives nonvanishing at \(\zeta(5)\), and the remaining
estimates establish coefficient integrality and bound the
determinant at that point.

In monomial coordinates the two Gram matrices have different
weights against the common measure. Write
\(D_a(t)=\prod_{i=1}^a(t+i^2)\) for this comparison.
In this construction, \(K=40n,\ L=3n,\ h=K-L=37n\), and the
unnormalized Hankel matrix is
\[
 \left[\J_X\!\left(\frac{D_L(t)^6\,t^{i+j}}{D_K(t)}\right)
                   \right]_{0\le i,j<h}.
\]
One copy of \(D_L\) cancels to leave \(D_L^5\) in the numerator
and the simple tail poles \(-j^2\) for \(L<j\le K\).
The coefficient matrix of \(X\) is a Vandermonde matrix times
a nonsingular diagonal matrix times the transposed Vandermonde
matrix at those poles. Thus the determinant has degree exactly
\(37n\) in \(X\).

For our determinant, the identity \eqref{eq:basis-monomial}
gives the matrix with weight \(C_m(t)^2/D_N(t)\), where
\(C_m(t)=(-1)^m tD_{m-1}(t)\).
The lower pole indices \(1,\ldots,m-1\) are canceled.
The remaining dependence on \(X\) has rank at most \(N-m+1\).
A change of basis in either polynomial space multiplies the
Gram determinant by the square of the basis determinant.
The weights have different orders of vanishing at the
canceled nodes, including the zero at \(t=0\) in our \(C_m^2\).
The local valuation estimates use these orders.

The preprint uses prime-dependent unimodular bases and allocates
degrees among reflected residue classes, with separate estimates for
the inner and outer prime ranges and a cutoff for small primes. A factorial
prefactor and the resulting prime factors give integer
polynomials whose values at \(\zeta(5)\) are smaller than
\(\exp(-139n^2/5)\) in the preprint's normalization.
In our proof the degree of the reduced restrictions \(g(c+pY)\)
controls the lower prime ranges, including the contribution of
the polynomial quotient. The upper range uses the common-root
gain of \eqref{eq:root-bound}. The residues and the polynomial
quotient share the available matrix dimension, so we bound their
losses together. Combining the signed local valuation bounds
gives the estimate for the primitive normalization factor
in \eqref{eq:primitive}.

Both arguments use logarithmic potentials. In the preprint, the
analytic bound comes from estimating the energy associated with the
repeated factorial weight. In our proof the exact product
of the monic norms \eqref{eq:gram-product} reduces the problem
to a family of weighted polynomial bounds. For each degree,
the positive measure \eqref{eq:eta-def} supplies a continuous
upper bound, and quantile roots turn it into a polynomial
bound. This yields the explicit integral in
\eqref{eq:decay-limit}. Each difference of logarithmic rates
uses the scale and determinant normalization of its own proof.

Both proofs reach the same contradiction. If \(\zeta(5)\) were
rational, clearing its denominator in the degree-\(O(n)\) integer
polynomials would give positive integers tending to zero.
The extra factor has logarithm \(O(n)\), so the quadratic
exponential decay persists. The preprint also obtains an irrationality-measure
bound by a perturbation argument, and our companion paper
\cite{quintic-measure} develops the quantitative extension of the
factorial-window method.

\subsection{An independent Pearson proof for the pair
 \texorpdfstring{$\zeta(5),\zeta(7)$}{zeta(5), zeta(7)}}\label{sec:pair}

Before the irrationality of \(\zeta(5)\) was established in September
2026, reducing Zudilin's four-value window \(\{5,7,9,11\}\)
\cite{zudilin01,zudilin04} to \(\{5,7\}\) would have been a
substantial improvement. The Pearson argument
gives the pair result independently, at derivative order two.

\begin{theorem}\label{thm:pair}
At least one of \(\zeta(5),\zeta(7)\) is irrational.
\end{theorem}
\begin{proof}
In Section~\ref{sec:pearson} take \(h=k=2\), hence \(t=3,\ q=9,\ d=5\).
Use \(M=100n\) and
\[
 (a_i)=n(67,67,67,63,60,56,52,49,45).
\]
Then \(\beta=226n\), and \eqref{eq:normalization} has denominator
\(((33n)!)^6\). Formula \eqref{eq:general-zeta-support} becomes
\[
 F_2=C_2+6B_3\,\zeta(5)+15B_5\,\zeta(7).
\]
Theorem~\ref{thm:general-square-rank} gives a nonzero minor
of order \(K=113n-1\) in the matrix of order \(N=113n+1\).
If both values were rational the selected minor would be
a nonzero rational number.

The contour uses slope \(3/5\), cutoff \(1/50\), and
\(42\) degree knots. The upper envelope in
\eqref{eq:majorant} is checked on \(10\,000\) cells of \([0,5]\),
with \eqref{eq:slope-tail} covering \(y\ge5\).
The arithmetic check uses \(45\,160\) prime cells and
\(600\,512\) residue boxes. It omits primes \(p\le M/500\)
from the cell calculation, charging \(1469/25000\)
for them by \eqref{eq:Pearson-lower}.
In the normalization \(M^2=(100n)^2\) the resulting certified
rates are
\[
 \mathcal A\le-\frac{479614583225774315472478503}
                    {128000000000000000000000000},
 \qquad
 \mathcal P\ge-\frac{356563923}{100000000}.
\]
The gap is greater than \(0.18134\). Since the bounds in
\eqref{eq:Pearson-upper} and \eqref{eq:Pearson-lower}
apply to the same minor, they contradict simultaneous
rationality. Section~\ref{sec:seven} describes the Lean
implication for the pair \cite{extensions-lean} and the
external certificate checks. The
\hyperref[sec:replay]{Electronic supplement} lists the files.
\end{proof}
\Needspace{11\baselineskip}
\section{Four odd zeta values starting at seven}\label{sec:four}

\begin{theorem}\label{thm:four}
At least one of \(\zeta(7),\zeta(9),\zeta(11),\zeta(13)\)
is irrational.
\end{theorem}
\begin{proof}
Take \(h=k=4\), so \(t=5,\ q=15,\ d=9\). Use \(M=100n\)
and the endpoints from \cite{four-note},
\[
 (a_i)=n(67,67,67,67,67,63,60,58,57,54,52,49,47,44,42).
\]
Thus \(\beta=361n\), the denominator in \eqref{eq:normalization}
is \(((33n)!)^{10}\), and \(N=\floor{361n/2}+1\).
Formula \eqref{eq:general-zeta-support} gives the four
arguments \(7,9,11,13\); Theorem~\ref{thm:general-square-rank}
selects a nonzero minor of order \(K=N-4\).

For the analytic estimate take the slope \(3/5\) contour,
\(45\) centers of radius cutoff \(1/50\), and \(42\) knots
on \(0\le s\le C=361/200\).
The certificate checks \(50\,000\) cells of \([0,5]\), and the
constant in \eqref{eq:slope-tail} is at most \(-33.82285507\).
The verified integral of the knot majorant satisfies
\[
 \int_0^C V(s)\,\dd s
 \le -\frac{13277632257660676586509793}{1024000000000000000000000}.
\]
Substituting in \eqref{eq:Pearson-upper} gives the analytic upper
rate \(-577853339/50000000\).

The arithmetic archive expresses its \(171\,504\) prime cells
in \(p/n\), with first endpoint \(1/20\) and last endpoint \(361\).
It checks \(3\,810\,331\) residue boxes. Its weighted sum in
the \(n^2\) normalization is bounded below by \(-114800\).
The omitted primes \(p\le n/20\) contribute a loss at most
\(40(361/2)/20=361\) on that scale. Dividing by \(100^2\)
and allowing slack gives the arithmetic lower rate \(-288/25\)
on the \(M^2\) scale. The gap \(\mathcal P-\mathcal A\)
is at least \(1853339/50000000=0.03706678\).
Under simultaneous rationality, a positive gap contradicts
\eqref{eq:Pearson-upper} and \eqref{eq:Pearson-lower}.
\end{proof}

Lean proves the four-value implication from the finite arithmetic
and analytic predicates, using only the standard foundational axioms.
The supplied-certificate wrapper in the original development has
eight local admissions. Two supply the logarithm and arctangent
intervals, five supply the rational identities and analytic grid
inequalities, and one supplies the finite arithmetic predicate.
External checks use outward-rounded Arb arithmetic \cite{johansson}
for the first two and exact integer and rational computations for
the other six. The four-value repository \cite{four-note} records
the separate checks and the formal audit.

\Needspace{11\baselineskip}
\section{Seven odd zeta values starting at nine}\label{sec:seven}

\begin{theorem}\label{thm:seven}
At least one of \(\zeta(9),\zeta(11),\ldots,\zeta(21)\)
is irrational.
\end{theorem}
\begin{proof}
Take \(h=6,\ k=7,\ t=7,\ q=23,\ d=14\). With \(M=100n\),
start the endpoint tuple with seven copies of \(67n\)
and take the remaining entries to be
\[
 n(63,61,60,58,58,57,55,54,52,51,49,48,46,45,43,42).
\]
This gives \(\beta=611n\) and the window
\([9,21]_{\mathrm{odd}}\) in \eqref{eq:general-zeta-support}.
The minor has order \(\floor{611n/2}-6\) by
Theorem~\ref{thm:general-square-rank}.
The contour again uses slope \(3/5\) and cutoff \(1/50\).
The complete analytic check uses \(10\,000\) cells and
\(42\) knots, and the arithmetic check uses \(549\,720\)
prime cells and \(11\,589\,780\) residue boxes. The loss
for \(p\le M/500\) is \(17719/50000\).
The analytic upper rate and the arithmetic lower rate satisfy
the following bounds on the \(M^2\) scale.
\[
 \mathcal A\le-\frac{21258342209004040687510465543}
                       {512000000000000000000000000},\qquad
 \mathcal P\ge-\frac{330598496543}{8100000000}.
\]
The gap satisfies \(\mathcal P-\mathcal A>0.70557\), so the
criterion in Section~\ref{sec:window-estimates} proves the assertion.
\end{proof}

The companion Lean development for the Pearson extensions
\cite{extensions-lean} proves the implications for
Theorems~\ref{thm:pair} and~\ref{thm:seven} from one analytic
and one arithmetic predicate for each window. The proofs use the
derivative series and the selected minors in the paper, and both
implications use only the standard foundational axioms. The wrappers
state the predicates as two named numerical assumptions for each
window. The complete finite computations are checked externally.
For the pair, the supplement supplies the exact integer and
outward interval checks.

\begin{corollary}\label{cor:two21}
At least two of \(\zeta(5),\zeta(7),\ldots,\zeta(21)\)
are irrational.
\end{corollary}
\begin{proof}
Theorems~\ref{thm:pair} and~\ref{thm:seven} supply an irrational
value in each of two disjoint blocks.
\end{proof}
Theorems~\ref{thm:single} and~\ref{thm:four} also give two
irrational values by the earlier endpoint \(13\). The
argument for Corollary~\ref{cor:two21} is independent of
the singleton theorem.

\Needspace{11\baselineskip}
\section{Two irrational zeta values at odd arguments from 7 to 41}\label{sec:fortyone}

\begin{theorem}\label{thm:two41}
At least two of the eighteen numbers
\(\zeta(7),\zeta(9),\ldots,\zeta(41)\) are irrational.
\end{theorem}

We combine the four-value window \(\{7,9,11,13\}\) from
Theorem~\ref{thm:four} with \([15,41]_{\mathrm{odd}}\).
The following proposition supplies an irrational value in the second window.

\begin{proposition}\label{prop:block15}
At least one of \(\zeta(15),\zeta(17),\ldots,\zeta(41)\)
is irrational.
\end{proposition}
\begin{proof}
Use \(h=12,\ k=14,\ t=13,\ q=43,\ d=27\), with \(M=100n\).
Start with thirteen endpoints \(66n\), followed by \(n\)
times the tuple
\begin{align*}
 ({}&64,64,63,63,62,61,61,60,59,59,58,57,57,56,55,\\
    &54,54,53,52,51,50,50,49,48,47,46,46,45,44,43).
\end{align*}
Here \(\beta=1189n\) and the denominator of \(\mathcal N_n\)
is \(((34n)!)^{26}\). The zeta arguments in
\eqref{eq:general-zeta-support} are \(13+2j\) for
\(1\le j\le14\). With \(N=\floor{1189n/2}+1\), the rank
bound gives \(K=N-13\).

The analytic certificate now uses slope \(2\). The \(40\)
centers have radius bound \(|\xi_\ell|+\tau\le21639/1600<14\).
The contour is split into \(15\,000\) cells, so the chord
allowance is \(1/7\,200\,000\); there are \(42\) degree
knots. For the infinite tail write \(r_y=|1+(2+i)y|\).
The factorial constant has the checked upper bound \(S\le-5\),
and the two root integrals give
\[
 G(y)\le -5+26\log(r_y+1)-\frac{2489}{50}\log(r_y-1).
\]
The basis contribution is at most \(2s\log(r_y^2+14)\).
Using \(\log(1+x)\le x\) for \(x>-1\) and
\(\log(1-x)\ge-x/(1-x)\) for \(0\le x<1\), the coefficient
of \(\log r_y\) cancels at \(s=C=1189/200\) and is
nonpositive for smaller \(s\). The remaining positive
terms are bounded by
\(26/r_y+(2489/50)/(r_y-1)+28C/r_y^2\).
For \(y\ge5\), \(r_y\ge11\), so the full expression in
\eqref{eq:majorant} is at most \(-24-2\pi(y-5)\).
Every saved knot height is at least \(-24\). Together
with the complete cell checks this supplies the majorant
with its integrable tail. The analytic upper rate satisfies
\[
 \mathcal A\le -\frac{50562676580405607654527914871}
                      {256000000000000000000000000}.
\]

The arithmetic grid has \(1\,069\,920\) prime cells and
\(29\,135\,881\) residue boxes. The all-prime constant
in \eqref{eq:Pearson-lower} is \(104\), so the omitted
primes \(p\le M/500\) cost at most \(15457/12500\).
Including this allowance gives the arithmetic lower bound
\[
 \mathcal P\ge -\frac{790074023041}{4050000000}.
\]
The gap satisfies \(\mathcal P-\mathcal A>2.43\), so the criterion
in Section~\ref{sec:window-estimates} proves the proposition.
\end{proof}
\begin{proof}[Proof of Theorem~\ref{thm:two41}]
The block in Proposition~\ref{prop:block15} is disjoint
from \(\{7,9,11,13\}\), which contains an irrational value
by Theorem~\ref{thm:four}.
\end{proof}

Lean proves Theorem~\ref{thm:two41} under four explicit finite
hypotheses, one analytic and one arithmetic for each block, in the
declaration
\path{Pearson41.two_odd_zeta7_to41_of_four_finite_certificates}
\cite{fortyone-note}. Its audited dependencies use only
the standard foundational axioms. External exact computations
validate the finite arithmetic and analytic checks for
\([15,41]_{\mathrm{odd}}\). The companion archives contain the
individual checks and an optional numerical kernel replay.
The recorded kernel runs cover the mathematical implication and
selected numerical checks. Complete numerical assembly of all
four inputs is a separate kernel check.

\section*{Electronic supplement}\label{sec:replay}
The electronic supplement collects the original finite data,
the checked numerical outputs, the Lean packages, and a
replay index. Its archive name is \path{odd_zeta_irrationality_supplement.zip}. The following entry points identify the
appropriate verification route for each result.

\begin{center}
\small
\begin{tabular}{@{}p{.25\linewidth}p{.70\linewidth}@{}}
\toprule
Result & Replay entry point\\
\midrule
\(\zeta(5)\) & Unpack \path{zeta5_lean_verified.zip} and run these commands
 in the extracted directory.\newline
 \verb|lake build|\newline
 \verb|lake env lean --trust=0 evidence/FinalAudit.lean|\\[2pt]
Pair and seven-value block & Unpack
 \path{Pearson_Extensions_5_and_9_Certificates.zip} and run this command
 in the extracted directory.\newline
 \verb|python3 verify_bundle.py|\newline
 The finite-certificate implications are in
 \path{Pearson_Extensions_Lean_Validation.zip}.\\[2pt]
Four-value block & Pinned Round 29 source and tables \cite{four-note}.
 After restoring and checking the archived data, run the following
 in \path{proof/}.\newline
 \verb|bash numerical/final29/reproduce.sh|\\[2pt]
Endpoint \(41\) & \path{Pearson_Two_Irrational_41_Certificates.zip}
 for the compact external data. For the Lean implication see
 \path{Pearson_Two_Irrational_41_Lean_Core.zip} and the audit
 command in its README.\\
\bottomrule
\end{tabular}
\end{center}

The Lean developments use version 4.33.1 with
Mathlib at \path{0df444a360eaa60ab8c11dca51a86af692955474}
and PrimeNumberTheoremAnd at
\path{650d31264be65f4cd6e70c45d8b25d86d482a761}.
The package manifests record the entire dependency
resolution. The replay index identifies the original
archives, their checksums, and the mathematical results
that use each certificate.

For the four-value block the repository includes compressed
copies of the analytic tables and an integrity checker.
After restoring the tables, one can replay the interval
checks, the analytic-grid rational comparisons, and the
arithmetic valuations separately. The pair, seven-value,
and endpoint-\(41\) archives retain the prime cells in
compressed form, together with the endpoint lists,
basis data, and degree-knot bounds. They also include
the code that reconstructs the residue boxes from the
cell endpoints and integer prices. Thus the finite
inequalities can be reproduced from the supplied data
and checked independently of the proofs that pass
from them to the determinant rates.

\Needspace{8\baselineskip}
\end{document}